\documentclass[11pt,a4paper,twoside]{article}

\usepackage[T1]{fontenc}
\usepackage{lmodern}
\usepackage{microtype}
\usepackage[margin=1in]{geometry}
\usepackage{amsmath,amssymb,amsthm}
\usepackage[hidelinks]{hyperref}

\newtheorem{theorem}{Theorem}[section]
\newtheorem{proposition}[theorem]{Proposition}
\newtheorem{corollary}[theorem]{Corollary}
\newtheorem{lemma}[theorem]{Lemma}
\theoremstyle{definition}
\newtheorem{example}[theorem]{Example}
\theoremstyle{remark}
\newtheorem{remark}[theorem]{Remark}
\newcommand{\Pm}{\mathbb P_m}
\newcommand{\Hm}{\mathbb H_m}
\newcommand{\Dm}{\mathcal D_m^\circ}
\newcommand{\Dreal}{\mathcal D_{2,\mathbb R}}
\newcommand{\altPhi}{\widehat\Phi}
\newcommand{\Tr}{\operatorname{Tr}}
\newcommand{\diag}{\operatorname{diag}}
\newcommand{\BW}{d_{\mathrm{BW}}}
\newcommand{\AI}{d_{\mathrm{AI}}}
\newcommand{\LE}{d_{\mathrm{LE}}}
\newcommand{\Th}{d_{\mathrm{Th}}}
\newcommand{\op}{\mathrm{op}}
\DeclareMathOperator{\arcosh}{arcosh}

\newcommand{\emailaddress}[1]{\href{mailto:#1}{\nolinkurl{#1}}}
\title{Metric characterizations of Transport Trace Divergences}
\author{%
  \begin{tabular}{@{}c@{\qquad}c@{}}
    Trung Hoa Dinh\textsuperscript{1} & Huajun Huang\textsuperscript{2} \\
    {\small\emailaddress{thdinh@troy.edu}} & {\small\emailaddress{huanghu@auburn.edu}} \\[5pt]
    Muritala Abiodun Ibrahim\textsuperscript{2} & Trung Dung Vuong\textsuperscript{3,4} \\
    {\small\emailaddress{mai0015@auburn.edu}} & {\small\emailaddress{vtdung@ptnk.edu.vn}} \\
    & {\footnotesize ORCID: \href{https://orcid.org/0000-0003-0118-377X}{0000-0003-0118-377X}}
  \end{tabular}\\[1.4ex]
  \begin{minipage}{0.96\textwidth}
    \centering\footnotesize
    \textsuperscript{1}Department of Mathematics and Statistics, Troy University, Troy, AL 36082, USA\\
    \textsuperscript{2}Department of Mathematics and Statistics, Auburn University, Auburn, AL 36849, USA\\
    \textsuperscript{3}High School for the Gifted, VNUHCM, 153 Nguyen Chi Thanh, An Dong Ward, Ho Chi Minh City, Vietnam\\
    \textsuperscript{4}Vietnam National University Ho Chi Minh City, Linh Xuan Ward, Ho Chi Minh City, Vietnam
  \end{minipage}%
}
\date{}

\hypersetup{
  pdftitle={Metric characterizations of Transport Trace Divergences},
  pdfauthor={Trung Hoa Dinh, Huajun Huang, Muritala Abiodun Ibrahim, Trung Dung Vuong}
}
\begin{document}
\maketitle

\begin{abstract}
	\normalsize
	We characterize the metric powers of the transport trace divergence
	$D_H(A,B)=\operatorname{Tr}[AH(A^{-1}\sharp B)]$ for continuous nonzero kernels $H\geq0$ with
	$H(1)=0$. In matrix size at least two, the existence of a metric power, joint continuous
	extension to singular states, data processing, and joint convexity are equivalent to
	$H(x)=\gamma(x-1)^2$ with $\gamma>0$. The resulting divergence is $\gamma d_{\rm BW}^2$, with
	metric exponents exactly $0<\theta\leq1/2$. Under a quadratic upper bound on $H$, we determine the optimal relaxed triangle
	constant for $D_H^\theta$ when $0<\theta\leq 1/2$, as well as the optimal
	data-processing and joint-convexity constants for $D_H$.  We apply these results to finite positive combinations of alternative-mean
	divergences and characterize the attainable quadratic combinations and their minimal
	representations.
\end{abstract}

\begin{quotation}
\end{quotation}

\section{Introduction}
\label{sec:intro}

Let $\Pm$ be the cone of positive definite complex Hermitian
$m\times m$ matrices. For $A,B\in\Pm$, the unique positive definite
solution of $RAR=B$ is the transport matrix $R=A^{-1}\sharp B$.
The Bures-Wasserstein distance satisfies
$$
\BW(A,B)^2
=\Tr A+\Tr B-2\Tr[(A^{1/2}BA^{1/2})^{1/2}]
=\Tr\bigl(A(R-I_m)^2\bigr);
$$
see \cite{BJL}. This representation suggests a basic classification
problem: for which scalar functions $H$ does a positive power of
\begin{equation}\label{eq:transport-functional}
	D_H(A,B)=\Tr\bigl(AH(A^{-1}\sharp B)\bigr)
\end{equation}
define a metric? We answer this question for every continuous
nonzero $H:(0,\infty)\to[0,\infty)$ with $H(1)=0$.

Our first theorem shows that the existence of a metric power of $D_H$ in any matrix size at least two forces
$$
H(x)=\gamma(x-1)^2,\qquad \gamma>0.
$$
Hence $D_H$ is a positive multiple of squared Bures-Wasserstein
distance, and its metric powers have exactly the exponents
$0<\theta\le1/2$. The triangle inequality alone is sufficient;
symmetry and separation need not be assumed. In fact, real
symmetric positive definite $2\times2$ matrices of trace one suffice to establish necessity. The same quadratic condition characterizes joint continuous extension to the closed real
qubit state space, contraction under diagonal pinching on its
faithful states, and joint convexity there
(Theorem~\ref{thm:transport-classification}). In the quadratic
case the extension is jointly convex and contractive under every
positive trace-preserving map in all finite dimensions.
No differentiability or growth condition on $H$ enters this
qualitative classification.

The proof compares positive definite pairs tending to the same
pair of rank-one states. For each fixed boundary pair, the
triangle inequality, continuous extension, or pinching
contractivity forces the limiting value to be independent of
the approaching transport matrix. Uniform order comparison of
the approximating states makes this argument possible for
merely continuous kernels. We then express the boundary
independence as a scalar functional equation and solve it,
obtaining the quadratic identity without a Taylor expansion of $H$.

Our second result determines the sharp constants when the exact
inequalities fail. Assume now that $H(x)\le b(x-1)^2$ for some
finite $b>0$, and set
$$
a_H=\inf_{x>0,\ x\ne1}\frac{H(x)}{(x-1)^2},
\qquad
b_H=\sup_{x>0,\ x\ne1}\frac{H(x)}{(x-1)^2}.
$$
When $a_H>0$, the optimal constants satisfy
$$
K_{\rm triangle}^{1/\theta}
=C_{\rm data\,processing}
=C_{\rm joint\,convexity}
=\frac{b_H}{a_H},
\qquad 0<\theta\le\frac12.
$$
Here the triangle inequality is applied to $D_H^\theta$, and
the other two inequalities to $D_H$. These constants, including
the comparison constants $a_H,b_H$, are already sharp on faithful
real qubit states. A fixed diagonal pinching suffices for the
data-processing lower bound, and midpoint convexity suffices for
the convexity lower bound. If $a_H=0$, none of the three relaxed
inequalities has a finite constant
(Theorems~\ref{thm:relaxed-triangle}
and~\ref{thm:optimal-data-convexity}).

An important application comes from alternative operator means.
Let $f:(0,\infty)\to(0,\infty)$ be operator monotone and
normalized by $f(1)=1$, as in Kubo-Ando theory \cite{KA}.
Dumitru, Franco, Kim, and Czerwi\'nska \cite{DFKC} introduced
the alternative mean
$$
A\widehat{\sigma}_f B
=f(A^{-1}\sharp B)A f(A^{-1}\sharp B).
$$
It includes weighted spectral geometric means for $f(x)=x^t$
and two-variable Bures-Wasserstein means for
$f(x)=(1-t)+tx$, where $0\le t\le1$. The choice $f(x)=\sqrt x$
gives the spectral geometric mean of Fiedler and Pt\'ak \cite{FP}.
Put $s=f'(1)$ and exclude the representatives $f\equiv1$ and
$f(x)=x$, so that $0<s<1$. The associated trace divergence is
\begin{equation}\label{eq:definition}
	\altPhi_f(A,B)
	=(1-s)\Tr A+s\Tr B
	-\Tr\bigl(Af(A^{-1}\sharp B)^2\bigr).
\end{equation}
Gan, Jeong, and Kim \cite{GJK} studied the weighted spectral
case $f(x)=x^t$ for $0<t\le1/2$. Vuong, Shudo, and Osaka
\cite{VSO} treated general $f$, establishing positivity,
comparison bounds, the diagonal Hessian, and a data-processing
characterization of the quadratic-square class.

Bhatia, Gaubert, and Jain \cite[Section~2]{BGJ} studied related
matrix divergences and gave examples whose square roots fail
the triangle inequality.

For nontrivial normalized operator-monotone functions $f_j$
and positive weights $c_j$, define
$$
\Psi_{\mathbf c}=\sum_{j=1}^N c_j\altPhi_{f_j},
\qquad Q(x)=\sum_{j=1}^N c_jf_j(x)^2.
$$
Theorem~\ref{thm:transport-classification} shows that
$\Psi_{\mathbf c}^\theta$ is a metric in matrix size at least two precisely
when $Q$ has degree at most two and $0<\theta\le1/2$.  The same polynomial condition characterizes
boundary continuity, data processing, and joint convexity
(Corollary~\ref{cor:metric-classification}).
If $Q(x)=\alpha+\beta x+\kappa x^2$, then
$\Psi_{\mathbf c}=(\beta/2)\BW^2$. For a single representative,
the data-processing and convexity characterization and the
parametrization of the quadratic-square class are due to
\cite[Theorem~4.1 and Corollary~4.2]{VSO}; that work also gives
a comparison-based data-processing bound
\cite[Corollary~4.3]{VSO}. Here we classify metric powers and continuous boundary extension for
general transport kernels and apply the classification to finite positive
combinations of alternative-mean divergences. We also determine the
optimal constants for the relaxed triangle, data-processing, and
joint-convexity inequalities. For the weighted spectral family, these
constants are explicit and are already optimal on faithful real qubit states. 

Our third result classifies the quadratic polynomials that can
occur in these combinations. They are exactly
$$
Q(x)=\alpha+\beta x+\kappa x^2,
\qquad \alpha,\kappa\ge0,\quad\beta>0.
$$
Every such polynomial admits a representation with at most two
functions. A single representative suffices exactly when
$\beta^2\ge4\alpha\kappa$
(Theorem~\ref{thm:attainable-quadratics}).
This classification preserves the entire polynomial $Q$.
The individual functions $f_j^2$ may all be nonquadratic even when
$\Psi_{\mathbf c}^{1/2}$ is a metric. In this case $\sqrt{Q/Q(1)}$
need not be operator monotone.

The remaining results describe the local and commutative
geometry. Every alternative-mean divergence has the same
Bures-Wasserstein Riemannian metric up to a positive factor.
We give its eigenbasis formula, identify the cubic asymmetry
term, and show that exponents greater than $1/2$ violate the
triangle inequality in every nonzero tangent direction.
For the harmonic representative $f(x)=2x/(1+x)$, the square root of
$\altPhi_f$ is a Hilbert-space distance on the positive definite part
of each fixed commutative matrix algebra. On $\Pm$ with $m\ge2$, its
optimal relaxed triangle constant is $\sqrt{3/2}$. The optimal
data-processing and joint-convexity constants for $\altPhi_f$ are
both $3/2$. 
Finally, normalized limits recover the affine-invariant
Riemannian, log-Euclidean, and Thompson distances for every
admissible $f$. The approximating functionals need not be
metrics at nonzero parameters.

Section~\ref{sec:prelim} recalls transport matrices and the
properties of root fidelity used below.
Section~\ref{sec:metric-powers} gives the characterization; Section~\ref{sec:quantitative} determines the optimal
constants. Section~\ref{sec:alternative} applies these results
to alternative means and classifies the attainable quadratics.
Section~\ref{sec:local-commutative} treats local geometry,
fidelity distances, and commutative metricity.
Section~\ref{sec:classical-limits} proves the three metric
limits, and Section~\ref{sec:further} records two further questions.

\section{Transport matrices and Bures-Wasserstein geometry}
\label{sec:prelim}

Write $\Hm$ for the real vector space of Hermitian matrices and
$\Dm=\{A\in\Pm:\Tr A=1\}$. Matrix powers and logarithms are defined by
spectral calculus. We write $X\preceq Y$ when $Y-X$ is positive semidefinite. We use the Hilbert-Schmidt norm $\|\cdot\|_2$ and the
operator norm $\|\cdot\|_{\op}$. All statements also hold for real symmetric
matrices by restriction. Unless otherwise stated, $m\ge1$.
Throughout, a quadratic polynomial is allowed to have degree less than two.
We denote the closed real qubit state space by
$$
\Dreal=\{A\in\mathbb R^{2\times2}: A=A^T\succeq0,\ \Tr A=1\}
$$
and its positive definite part by $\Dreal^\circ$.

For $A,B\in\Pm$, their geometric mean is
$$
A\sharp B
=A^{1/2}(A^{-1/2}BA^{-1/2})^{1/2}A^{1/2},
$$
as introduced by Pusz and Woronowicz \cite{PW}. We shall use
the matrices
\begin{equation}\label{eq:R-C}
	R=A^{-1}\sharp B
	=A^{-1/2}(A^{1/2}BA^{1/2})^{1/2}A^{-1/2},
	\qquad
	C_{A,B}=A^{-1/2}BA^{-1/2}.
\end{equation}
The Riccati characterization of the geometric mean
\cite[Section~2]{BJL} shows that $R$ is the unique positive definite
matrix satisfying $RAR=B$.

The transport matrix $R$ generally differs from $C_{A,B}^{1/2}$.
To express the Bures-Wasserstein distance in terms of $R$, define
the root fidelity by
$$
F(A,B)=\Tr[(A^{1/2}BA^{1/2})^{1/2}],
\qquad A,B\in\Pm.
$$
On trace-one matrices, $F(A,B)^2$ is the fidelity in the convention
of \cite[Section~III]{GLN}. The definition of $R$ and cyclicity
of the trace give $\Tr(AR)=F(A,B)$. Together with $RAR=B$,
this yields
\begin{equation}\label{eq:BW}
	\BW(A,B)^2
	=\Tr\bigl(A(R-I_m)^2\bigr)
	=\Tr A+\Tr B-2F(A,B).
\end{equation}
The Bures-Wasserstein distance $\BW$ is a metric on $\Pm$;
see \cite[Section~2]{BJL}.
The formula in \eqref{eq:BW} involving root fidelity extends
continuously to the positive semidefinite cone, by continuity of the
matrix square root.

We also use the following equivalent form of the factor formula
in \cite[Theorem~1]{BJL}:
\begin{equation}\label{eq:factor-formula}
	\BW(XX^*,YY^*)
	=\min_{U\text{ unitary}}\|X-YU\|_2
	\le\|X-Y\|_2,
\end{equation}
where $X,Y$ are invertible $m\times m$ matrices.

Indeed, the polar decompositions $X=A^{1/2}U_X$ and
$Y=B^{1/2}U_Y$ reduce the minimization to the standard formula
$\min_W\|A^{1/2}-B^{1/2}W\|_2$, since $U_YUU_X^*$ ranges over
all unitary matrices. Choosing $U=I_m$ gives the inequality.
For real $X,Y$, the same statement holds with orthogonal matrices.

The following classical properties of root fidelity will be used in
Sections~\ref{sec:metric-powers} and~\ref{sec:quantitative}; see also \cite{UC}.
We include the proof to make the role of positivity of the map explicit.

\begin{lemma}[Convexity and contraction of squared BW distance]
	\label{lem:BW-convexity-contraction}
	The function $\BW^2$ is jointly convex on positive semidefinite pairs.
	For every positive trace-preserving linear map $\Phi$ between finite
	matrix algebras,
	$$
	\BW(\Phi(A),\Phi(B))\le \BW(A,B)\qquad(A,B\succeq0).
	$$
\end{lemma}
\begin{proof}
	For positive definite $A,B$, root fidelity has the variational formula
	\begin{equation}\label{eq:fidelity-variational}
		F(A,B)=\frac12\inf_{X>0}\{\Tr(AX)+\Tr(BX^{-1})\}.
	\end{equation}
	Indeed, if $R=A^{-1}\sharp B$, then
	$$
	\Tr(AX)+\Tr(BX^{-1})-2F(A,B)
	=\Tr\bigl((X-R)A(X-R)X^{-1}\bigr)\ge0,
	$$
	with equality at $X=R$.  The infimum in
	\eqref{eq:fidelity-variational} is jointly concave in $(A,B)$, so
	\eqref{eq:BW} gives joint convexity of $\BW^2$.
	
	The adjoint $\Phi^*$ is positive and unital.  Consequently,
	$\Phi^*(X^{-1})\succeq\Phi^*(X)^{-1}$ for $X>0$.
	For completeness, if $X=\sum_i x_iP_i$ and $M_i=\Phi^*(P_i)$, the
	positive block matrix
	$$
	\sum_i
	\begin{pmatrix}x_iM_i&M_i\\M_i&x_i^{-1}M_i\end{pmatrix}
	=\begin{pmatrix}\Phi^*(X)&I\\I&\Phi^*(X^{-1})\end{pmatrix}
	\succeq0
	$$
	gives this inequality by the Schur complement.  Therefore,
	$$
	\begin{aligned}
		2F(\Phi(A),\Phi(B))
		&=\inf_{X>0}\{\Tr(A\Phi^*(X))+\Tr(B\Phi^*(X^{-1}))\}\\
		&\ge\inf_{X>0}\{\Tr(A\Phi^*(X))+\Tr(B\Phi^*(X)^{-1})\}\\
		&\ge2F(A,B).
	\end{aligned}
	$$
	Initially this argument applies when the inputs and outputs are positive
	definite.  For general $A,B\succeq0$, restrict the codomain to the support
	of $\Phi(I)$ and apply the result to $A+\varepsilon I,B+\varepsilon I$.
	Continuity of root fidelity and trace preservation then give the stated
	contraction.  Joint convexity also extends by continuity.
\end{proof}

\section{Qualitative characterizations}
\label{sec:metric-powers}

For a continuous function $H:(0,\infty)\to[0,\infty)$ with $H(1)=0$, define
$$
D_H(A,B)=\Tr\bigl[A H(A^{-1}\sharp B)\bigr],\qquad A,B\in\Pm.
$$
The functional is invariant under simultaneous unitary conjugation.
It also satisfies $D_H(rA,rB)=rD_H(A,B)$ for $r>0$.
We first establish the boundary construction used throughout the paper.
No growth condition on $H$ is needed in this section.

\begin{lemma}[Rank-one boundary limits]\label{lem:rank-one-boundary}
	Let $H:(0,\infty)\to[0,\infty)$ be continuous with $H(1)=0$.
	Fix $0<t<1$, put $u=\sqrt{1-t^2}$, $v=(u,t)^T$, and $e_1=(1,0)^T$,
	and call $c$ admissible if $c>t^2/u$. For admissible $c$ and
	$\varepsilon>0$, set
	$$
	R_c=\begin{pmatrix}u&t\\t&c\end{pmatrix},\qquad
	E_\varepsilon=\diag(1,\varepsilon),\qquad
	A_\varepsilon=\frac{E_\varepsilon}{1+\varepsilon},\qquad
	B_{\varepsilon,c}
	=\frac{R_cE_\varepsilon R_c}{1+\varepsilon(t^2+c^2)}.
	$$
	Then $A_\varepsilon,B_{\varepsilon,c}\in\Dreal^\circ$ and
	$$
	A_\varepsilon\longrightarrow e_1e_1^T,\qquad
	B_{\varepsilon,c}\longrightarrow vv^T,\qquad
	D_H(A_\varepsilon,B_{\varepsilon,c})\longrightarrow L_c(t),
	$$
	where
	\begin{equation}\label{eq:general-L}
		L_c(t)=[H(R_c)]_{11}.
	\end{equation}
	For every fixed pair of admissible parameters $c,d$,
	$$
	D_H(B_{\varepsilon,c},B_{\varepsilon,d})\longrightarrow0,
	\qquad
	D_H(B_{\varepsilon,d},B_{\varepsilon,c})\longrightarrow0.
	$$
\end{lemma}

\begin{proof}
	The condition $uc>t^2$ ensures $R_c>0$, and $u^2+t^2=1$ gives the
	trace normalizations. The Riccati characterization yields
	$$
	A_\varepsilon^{-1}\sharp B_{\varepsilon,c}
	=\sqrt{\frac{1+\varepsilon}{1+\varepsilon(t^2+c^2)}}\,R_c.
	$$
	The first limits and \eqref{eq:general-L} now follow from continuity
	of functional calculus.
	
	It remains to compare two approximations to the same rank-one state.
	Write $w_c=(t,c)^T$, so that
	$$
	B_{\varepsilon,c}
	=\frac{vv^T+\varepsilon w_cw_c^T}{1+\varepsilon\|w_c\|^2}.
	$$
	The vectors $v,w_c$ form a basis. Express $w_d=a v+bw_c$, where
	$b=(ud-t^2)/(uc-t^2)>0$. In the basis $[v,w_c]$, comparison of
	$vv^T+\varepsilon w_dw_d^T$ with $vv^T+\varepsilon w_cw_c^T$
	reduces, after congruence by $\diag(1,\varepsilon^{-1/2})$, to
	comparison of
	$$
	\begin{pmatrix}
		1+\varepsilon a^2&\sqrt\varepsilon\,ab\\
		\sqrt\varepsilon\,ab&b^2
	\end{pmatrix}
	\quad\hbox{with}\quad I_2.
	$$
	The displayed matrix tends to $\diag(1,b^2)>0$. The normalization
	factors also tend to one. Hence there are constants $\alpha,\beta>0$,
	independent of sufficiently small $\varepsilon$, such that
	$$
	\alpha B_{\varepsilon,c}\preceq B_{\varepsilon,d}
	\preceq\beta B_{\varepsilon,c}.
	$$
	Monotonicity of the geometric mean implies that the transport matrix
	$T_\varepsilon=B_{\varepsilon,c}^{-1}\sharp B_{\varepsilon,d}$ satisfies
	$\sqrt\alpha I_2\preceq T_\varepsilon\preceq\sqrt\beta I_2$.
	Along any convergent subsequence, its limit $T>0$ therefore satisfies
	$Tvv^TT=vv^T$. Thus $Tv=v$, since positivity excludes $Tv=-v$.
	Continuity gives
	$$
	\Tr\bigl[B_{\varepsilon,c}H(T_\varepsilon)\bigr]
	\longrightarrow v^TH(T)v=H(1)=0.
	$$
	Every subsequence has a further subsequence with this limit, proving
	the first vanishing assertion. Interchanging $c$ and $d$ proves the
	second.
\end{proof}

\begin{lemma}[Scalar characterization]\label{lem:scalar-rigidity}
	Let $H:(0,\infty)\to[0,\infty)$ be continuous with $H(1)=0$.
	Suppose that, for every $0<t<1$, the quantity $L_c(t)$ in
	\eqref{eq:general-L} is independent of the admissible parameter $c$.
	Then $H(x)=\gamma(x-1)^2$ for some $\gamma\ge0$.
\end{lemma}

\begin{proof}
	Fix $0<a<1<b$. The probability weights
	$$
	\mu_a=\frac{b^2-1}{b^2-a^2},\qquad
	\mu_b=\frac{1-a^2}{b^2-a^2}
	$$
	have second moment one and first moment
	$u=(1+ab)/(a+b)\in(0,1)$. A positive definite real symmetric
	matrix with eigenvalues $a,b$ and these spectral weights relative to
	$e_1$ has the form
	$$
	R=\begin{pmatrix}u&\sqrt{1-u^2}\\
		\sqrt{1-u^2}&a+b-u\end{pmatrix}.
	$$
	The hypothesis implies that
	\begin{equation}\label{eq:scalar-moment-identity}
		\frac{(b^2-1)H(a)+(1-a^2)H(b)}{b^2-a^2}=\ell(u)
	\end{equation}
	depends only on $u$.
	
	Set
	$$
	p=\frac{1-a}{1+a},\quad q=\frac{b-1}{b+1},\quad
	F(p)=\frac{H(a)}{1-a^2},\quad G(q)=\frac{H(b)}{b^2-1}.
	$$
	Then $p,q\in(0,1)$, $u=(1-pq)/(1+pq)$, and
	$$
	\frac{(1-a^2)(b^2-1)}{b^2-a^2}
	=\frac{2(1-u)}{p+q}.
	$$
	Thus \eqref{eq:scalar-moment-identity} has the form
	\begin{equation}\label{eq:scalar-functional-equation}
		F(p)+G(q)=(p+q)J(pq),\qquad p,q\in(0,1).
	\end{equation}
	Interchanging $p,q$ shows that $F-G$ is constant. With
	$V=(F+G)/2$, equation \eqref{eq:scalar-functional-equation} becomes
	$V(p)+V(q)=(p+q)J(pq)$. Its specialization to $p=q$ yields
	$$
	V(p)+V(q)=\frac{p+q}{\sqrt{pq}}V(\sqrt{pq}).
	$$
	Consequently, the continuous function $w(s)=V(e^{-s})$, $s>0$,
	satisfies
	$$
	w(s+h)+w(s-h)=2\cosh(h)w(s),\qquad |h|<s.
	$$
	Integrating over $0<h<\delta<s$ gives
	$$
	w(s)=\frac{1}{2\sinh\delta}
	\int_{s-\delta}^{s+\delta}w(z)\,dz.
	$$
	For fixed sufficiently small $\delta$, this identity first gives local
	continuous differentiability and then twice continuous differentiability.
	Differentiating the preceding functional equation twice in $h$ at zero
	gives $w''=w$. Hence
	$$
	V(p)=\gamma p+\frac{\eta}{p}.
	$$
	Continuity of $H$ at one implies
	$pF(p)\to0$ and $pG(p)\to0$ as $p\downarrow0$, so $\eta=0$.
	Since $F,G\ge0$ and $F+G=2\gamma p\to0$, their constant difference
	is zero. We obtain $F(p)=G(p)=\gamma p$ with $\gamma\ge0$.
	Reversing the substitutions proves $H(x)=\gamma(x-1)^2$ on
	$(0,\infty)$.
\end{proof}

\begin{theorem}[Equivalent characterizations]\label{thm:transport-classification}
	Let $H:(0,\infty)\to[0,\infty)$ be continuous, with $H(1)=0$ and
	$H\not\equiv0$, and fix $m\ge2$. Let $\mathcal E$ denote diagonal
	pinching on real symmetric $2\times2$ matrices. The following conditions
	are equivalent:
	\begin{enumerate}
		\item $D_H^{1/2}$ is a metric on $\Pm$;
		\item $D_H^\theta$ satisfies the triangle inequality on $\Dreal^\circ$
		for some $\theta>0$;
		\item $D_H$ admits a jointly continuous extension from
		$\Dreal^\circ\times\Dreal^\circ$ to $\Dreal\times\Dreal$;
		\item $D_H(\mathcal E(A),\mathcal E(B))\le D_H(A,B)$ for all
		$A,B\in\Dreal^\circ$;
		\item $D_H$ satisfies data processing under every positive
		trace-preserving linear map between finite matrix algebras,
		whenever the inputs and outputs are positive definite;
		\item $D_H$ is jointly convex on $\Dreal^\circ\times\Dreal^\circ$;
		\item $H(x)=\gamma(x-1)^2$ for all $x>0$, where $\gamma=H(2)>0$.
	\end{enumerate}
	Condition (v) remains equivalent if only completely positive trace-preserving maps are tested.
	In this case $D_H=\gamma\BW^2$ in every matrix size. Its continuous
	extension to positive semidefinite pairs is jointly convex and satisfies
	data processing under every positive trace-preserving map.
	
	More precisely, for each fixed $\theta>0$, the following are equivalent:
	$D_H^\theta$ is a metric on $\Pm$; it satisfies the triangle inequality
	on $\Pm$; it is a metric on $\Dm$; it satisfies the triangle inequality
	on $\Dm$; and condition \textup{(vii)} holds with $0<\theta\le1/2$.
	The necessity assertion can be tested on $\Dreal^\circ$ alone, and
	the same characterizations hold for real symmetric cones.
\end{theorem}

\begin{proof}
	Suppose first that (ii) holds. Apply the triangle inequality to
	$A_\varepsilon,B_{\varepsilon,d},B_{\varepsilon,c}$ in that order,
	using Lemma~\ref{lem:rank-one-boundary}. Taking $\varepsilon\downarrow0$
	gives $L_c(t)^\theta\le L_d(t)^\theta$. Interchanging $c,d$ gives
	equality. Lemma~\ref{lem:scalar-rigidity} now yields (vii), with
	$\gamma>0$ because $H\not\equiv0$.
	
	Condition (iii) also makes $L_c(t)$ independent of $c$, since all the
	pairs in Lemma~\ref{lem:rank-one-boundary} converge to
	$(e_1e_1^T,vv^T)$. Thus (iii) implies (vii).
	
	To prove (iv)$\Rightarrow$(vii), fix $t$ and admissible $c,d$, and put
	$P=e_1e_1^T$, $T=vv^T$. Let $\mathcal E_c$ be pinching in an
	orthonormal eigenbasis of $R_c$. Orthogonal invariance transfers (iv)
	to $\mathcal E_c$. Since the off-diagonal entry of $R_c$ is nonzero,
	$e_1$ has nonzero components in both eigendirections; hence
	$\mathcal E_c(P)>0$. Also $T=R_cPR_c$, so
	$$
	\mathcal E_c(T)=R_c\mathcal E_c(P)R_c>0.
	$$
	The transport matrix of this pinched pair is $R_c$. Since $H(R_c)$
	is diagonal in the pinching basis,
	$$
	D_H(\mathcal E_c(P),\mathcal E_c(T))
	=\Tr\bigl[\mathcal E_c(P)H(R_c)\bigr]
	=\Tr\bigl[PH(R_c)\bigr]=L_c(t).
	$$
	Apply (iv) with $\mathcal E_c$ to
	$(A_\varepsilon,B_{\varepsilon,d})$. The pinched pair converges to
	the positive definite pair above. Letting $\varepsilon\downarrow0$
	therefore gives $L_c(t)\le L_d(t)$. Interchanging $c,d$ and using
	Lemma~\ref{lem:scalar-rigidity} proves (vii).
	
	Condition (v) implies (iv), even when it is restricted to completely
	positive maps, since pinching is completely positive and trace preserving.
	Since $\mathcal E(X)=(X+UXU^T)/2$, where $U=\diag(1,-1)$,
	joint convexity and simultaneous orthogonal invariance give
	(vi)$\Rightarrow$(iv). Conversely, (vii) and \eqref{eq:BW} give
	$D_H=\gamma\BW^2$. The metric property of $\BW$ gives (i).
	Continuity of the root-fidelity formula gives (iii).
	Lemma~\ref{lem:BW-convexity-contraction} gives (v), (vi), and
	the assertions on positive semidefinite matrices, hence also (iv).
	
	For $m>2$, fix $0<r<1$ and embed $A\in\Dreal^\circ$ as
	$$
	A\longmapsto rA\oplus\frac{1-r}{m-2}I_{m-2}.
	$$
	The transport matrix is $(A^{-1}\sharp B)\oplus I_{m-2}$, and
	$H(1)=0$ shows that this embedding multiplies every divergence by
	$r$. Thus a triangle inequality on $\Dm$, or on $\Pm$, implies
	the same triangle inequality on $\Dreal^\circ$. In particular,
	(i) implies (ii).
	
	It remains to identify the admissible exponents. Let $A=I_2/2$ and
	$Y=\diag(1,-1)$. For small $s>0$, the three states $A,A+sY,A+2sY$
	are positive definite. The scalar square-root expansion gives
	$$
	\begin{aligned}
		\BW(A,A+2sY)&=2s+o(s),\\
		\BW(A,A+sY)&=s+o(s),\\
		\BW(A+sY,A+2sY)&=s+o(s).
	\end{aligned}
	$$
	After $D_H=\gamma\BW^2$ has been established, its triangle inequality
	with exponent $\theta$ therefore implies $2^{2\theta}\le2$.
	Hence $\theta\le1/2$. Conversely, for $0<\theta\le1/2$,
	$\gamma^\theta\BW^{2\theta}$ is a metric. This proves all the
	fixed-exponent assertions.
\end{proof}

\begin{remark}\label{rem:upper-bound-only}
	The only normalization imposed on the kernel in
	Theorem~\ref{thm:transport-classification} is $H(1)=0$; neither a
	differentiability assumption nor a quadratic growth bound is required.
	If $H\equiv0$, every positive power of $D_H$ satisfies the triangle
	inequality but is not a metric. The assumption $H\not\equiv0$ excludes
	this degenerate case.
\end{remark}

\section{Optimal constants}
\label{sec:quantitative}

The qualitative theorem requires only continuity and $H(1)=0$.
The quantitative results in this section assume a finite quadratic
upper bound:
\begin{equation}\label{eq:quantitative-assumptions}
	H:(0,\infty)\to[0,\infty)\ \hbox{is continuous},\qquad
	H\not\equiv0,\qquad H(x)\le b(x-1)^2\quad(x>0),
\end{equation}
where $b>0$. Define
\begin{equation}\label{eq:quadratic-ratio-bounds}
	q_H(x)=\frac{H(x)}{(x-1)^2}\quad(x\ne1),\qquad
	a_H=\inf_{x>0,\ x\ne1}q_H(x),\qquad
	b_H=\sup_{x>0,\ x\ne1}q_H(x).
\end{equation}
Then $0\le a_H\le b_H\le b$ and $b_H>0$.
Functional calculus and~\eqref{eq:BW} give
\begin{equation}\label{eq:transport-comparison}
	a_H\BW(A,B)^2\le D_H(A,B)\le b_H\BW(A,B)^2.
\end{equation}

\subsection{Boundary asymptotics and sharp comparison}

\begin{lemma}[Quadratic boundary asymptotics]
	\label{lem:boundary-asymptotic}
	Suppose~\eqref{eq:quantitative-assumptions} holds.
	For each fixed $c>0$, $c\ne1$, the boundary value in
	Lemma~\ref{lem:rank-one-boundary} satisfies, as $t\downarrow0$,
	\begin{equation}\label{eq:general-asymptotic}
		L_c(t)=t^2q_H(c)+o(t^2).
	\end{equation}
\end{lemma}
\begin{proof}
	Fix $c>0$, $c\ne1$, and let $t\downarrow0$. Then $c$ is
	admissible for all sufficiently small $t$, and $|c-u|$ stays bounded
	away from zero. Denote by $\lambda_1$ and $\lambda_c$ the eigenvalues
	of $R_c$ converging to $1$ and $c$, respectively; these labels do not
	indicate their increasing order. The quadratic formula, with the eigenvalues labelled as above, gives
	$$
	\lambda_1
	=u+\frac{c-u}{2}
	\left(1-\sqrt{1+\frac{4t^2}{(c-u)^2}}\right),
	\qquad
	\lambda_c=u+c-\lambda_1.
	$$
	Using $\sqrt{1+s}=1+s/2+O(s^2)$ and $u=1+O(t^2)$,
	we obtain
	$$
	\lambda_1=u-\frac{t^2}{c-u}+O(t^4)=1+O(t^2),\qquad
	\lambda_c=c+\frac{t^2}{c-u}+O(t^4).
	$$
	The spectral projection of $R_c$ corresponding to $\lambda_c$ is
	$$
	P_c=\frac{R_c-\lambda_1I_2}{\lambda_c-\lambda_1}.
	$$
	Using the eigenvalue expansions and the fact that $|c-u|$ stays
	bounded away from zero, we obtain
	$$
	[P_c]_{11}=\frac{u-\lambda_1}{\lambda_c-\lambda_1}
	=\frac{t^2/(c-u)+O(t^4)}{(c-u)+O(t^2)}
	=\frac{t^2}{(c-u)^2}+O(t^4).
	$$
	Since $H(R_c)=H(\lambda_1)(I_2-P_c)+H(\lambda_c)P_c$, taking the
	$(1,1)$ entry gives
	$$
	L_c(t)=(1-[P_c]_{11})H(\lambda_1)+[P_c]_{11}H(\lambda_c).
	$$
	The upper quadratic bound and $\lambda_1=1+O(t^2)$ imply
	$0\le H(\lambda_1)\le b(\lambda_1-1)^2=O(t^4)$.
	Also, $\lambda_c\to c$, so continuity of $H$ at $c$ gives
	$H(\lambda_c)=H(c)+o(1)$. Combining these estimates yields
	$$
	L_c(t)=O(t^4)+\left(\frac{t^2}{(c-u)^2}+O(t^4)\right)
	\bigl(H(c)+o(1)\bigr)=\frac{t^2H(c)}{(c-u)^2}+o(t^2).
	$$
	Since $u\to1$ and $c\ne1$, this proves \eqref{eq:general-asymptotic}.
\end{proof}

\begin{proposition}[Sharp quadratic comparison]
	\label{prop:sharp-comparison}
	Under~\eqref{eq:quantitative-assumptions}, the constants $a_H,b_H$
	in~\eqref{eq:transport-comparison} are optimal on $\Dreal^\circ$,
	on $\Dm$, and on $\Pm$ for every $m\ge2$.
\end{proposition}
\begin{proof}
	For fixed $t$ and $c$, continuity of the root-fidelity formula gives
	$$
	\lim_{\varepsilon\downarrow0}\BW(A_\varepsilon,B_{\varepsilon,c})^2
	=2(1-\sqrt{1-t^2}).
	$$
	Since $2(1-\sqrt{1-t^2})/t^2\to1$, \eqref{eq:general-asymptotic} yields
	$$
	\lim_{t\downarrow0}\lim_{\varepsilon\downarrow0}
	\frac{D_H(A_\varepsilon,B_{\varepsilon,c})}
	{\BW(A_\varepsilon,B_{\varepsilon,c})^2}
	=q_H(c)\qquad(c>0,\ c\ne1).
	$$
	Taking the infimum and supremum over $c$ proves the assertion. The trace-one
	embedding in Theorem~\ref{thm:transport-classification} scales both squared BW
	distance and $D_H$ by the same factor, so these constants are optimal on
	$\Dm$ and $\Pm$ for every $m\ge2$ as well.
\end{proof}

\subsection{The optimal relaxed triangle constant}

\begin{theorem}[Optimal relaxed triangle constant]\label{thm:relaxed-triangle}
	Suppose that $H$ satisfies~\eqref{eq:quantitative-assumptions}.
	For $x>0$, $x\ne1$, put $q_H(x)=H(x)/(x-1)^2$, and denote its
	infimum and supremum by $a_H$ and $b_H$, respectively.
	Fix $m\ge2$ and $0<\theta\le1/2$. If $a_H>0$, the smallest constant $K$ such that
	\begin{equation}\label{eq:optimal-triangle}
		D_H(A,C)^\theta\le
		K\bigl(D_H(A,B)^\theta+D_H(B,C)^\theta\bigr)
		\qquad (A,B,C\in\Pm)
	\end{equation}
	is $K_{\rm opt}=(b_H/a_H)^\theta$. If $a_H=0$, no finite
	constant satisfies~\eqref{eq:optimal-triangle}. Both assertions hold on
	$\Dm$ and on $\Dreal^\circ$.
\end{theorem}
\begin{proof}
	Suppose first that $a_H>0$. By \eqref{eq:transport-comparison},
	$a_H\BW^2\le D_H\le b_H\BW^2$. Since $\BW^{2\theta}$ is a metric,
	applying its triangle inequality between these two bounds gives
	\eqref{eq:optimal-triangle} with $K=(b_H/a_H)^\theta$.
	
	Conversely, suppose a finite $K$ satisfies \eqref{eq:optimal-triangle} on
	the real trace-one $2\times2$ matrices. Fix $c,d>0$ different from $1$
	and take $t>0$ small enough that both parameters are admissible in
	Lemma~\ref{lem:rank-one-boundary}.
	Use $A_\varepsilon$, $B_{\varepsilon,d}$, $B_{\varepsilon,c}$, in that
	order. As $\varepsilon\downarrow0$, the two divergences from
	$A_\varepsilon$ tend to $L_d(t)$ and $L_c(t)$, respectively, while
	$D_H(B_{\varepsilon,d},B_{\varepsilon,c})\to0$. Hence
	$L_c(t)^\theta\le K L_d(t)^\theta$. Dividing by $t^{2\theta}$ and
	using Lemma~\ref{lem:boundary-asymptotic} as $t\downarrow0$ gives
	$q_H(c)^\theta\le K q_H(d)^\theta$. Taking the supremum in $c$ and the
	infimum in $d$ gives $b_H^\theta\le K a_H^\theta$. Since $H$ is
	nonnegative and not identically zero, $b_H>0$. Hence $a_H>0$ and
	$K\ge(b_H/a_H)^\theta$.
	
	For $m>2$, the trace-one embedding $A\mapsto wA\oplus
	\frac{1-w}{m-2}I_{m-2}$, $0<w<1$, used in
	Theorem~\ref{thm:transport-classification} multiplies every divergence
	by $w$. The factor $w^\theta$ cancels in \eqref{eq:optimal-triangle},
	so the same restriction on $K$ holds on $\Dm$ and hence on $\Pm$.
\end{proof}

No symmetry assumption on $D_H$ is needed. In particular, if
\eqref{eq:optimal-triangle} holds with $K=1+\delta$, $\delta\ge0$, then
$$
1\le \frac{H(x)}{a_H(x-1)^2}
\le (1+\delta)^{1/\theta}
\qquad(x>0,\ x\ne1).
$$

\subsection{Optimal data-processing and joint-convexity constants}

The same ratio of scalar comparison constants is optimal for two
other inequalities. For a single alternative-mean divergence, a
comparison-based data-processing upper bound appears in
\cite[Corollary~4.3]{VSO}; the next theorem establishes sharpness
for general transport kernels and gives the identical optimal
joint-convexity constant.

\begin{theorem}[Optimal data-processing and convexity constants]
	\label{thm:optimal-data-convexity}
	Let $H:(0,\infty)\to[0,\infty)$ be continuous and nonzero, and suppose
	$H(x)\le b(x-1)^2$ for some finite $b>0$.  Define $a_H,b_H$ as in
	\eqref{eq:quadratic-ratio-bounds}.  If $a_H>0$, then
	$$
	C_H=\frac{b_H}{a_H}
	$$
	is the least constant in each of the following inequalities:
	\begin{enumerate}
		\item for diagonal pinching $\mathcal E$ and all $A,B\in\Dreal^\circ$,
		\begin{equation}\label{eq:relaxed-pinching}
			D_H(\mathcal E(A),\mathcal E(B))\le C_HD_H(A,B);
		\end{equation}
		\item for every positive trace-preserving linear map
		$\Phi:M_m(\mathbb C)\to M_n(\mathbb C)$, in all finite sizes,
		\begin{equation}\label{eq:relaxed-data-processing}
			D_H(\Phi(A),\Phi(B))\le C_HD_H(A,B),
		\end{equation}
		whenever $A,B$ and $\Phi(A),\Phi(B)$ are positive definite;
		\item for all positive definite $A_1,A_2,B_1,B_2$ in any fixed size
		$m\ge2$ and $0\le\lambda\le1$,
		\begin{equation}\label{eq:relaxed-joint-convexity}
			\begin{split}
				&D_H((1-\lambda)A_1+\lambda A_2,
				(1-\lambda)B_1+\lambda B_2)\\
				&\hspace{1cm}\le C_H\bigl((1-\lambda)D_H(A_1,B_1)
				+\lambda D_H(A_2,B_2)\bigr).
			\end{split}
		\end{equation}
	\end{enumerate}
	The constant in (iii) is already optimal for $\lambda=1/2$ on
	$\Dreal^\circ$.  The same optimal constants hold on $\Dm$, and in (ii)
	when maps are restricted to any one fixed input and output size
	$m=n\ge2$.  If $a_H=0$, none of (i)-(iii) holds with a finite constant.
\end{theorem}
\begin{proof}
	Suppose first that $a_H>0$.  By \eqref{eq:transport-comparison} and
	Lemma~\ref{lem:BW-convexity-contraction},
	$$
	\begin{aligned}
		D_H(\Phi(A),\Phi(B))
		&\le b_H\BW(\Phi(A),\Phi(B))^2\\
		&\le b_H\BW(A,B)^2
		\le\frac{b_H}{a_H}D_H(A,B).
	\end{aligned}
	$$
	The same comparison, using joint convexity of $\BW^2$, proves (iii).
	In particular, the proposed constant is valid in (i).
	
	Conversely, suppose that (i) holds with a finite constant $C$.
	Simultaneous orthogonal invariance of $D_H$ gives the same inequality
	for pinching in any real orthonormal basis.  Fix $c,d>0$, different from
	$1$, and take $t>0$ small enough that both are admissible in
	Lemma~\ref{lem:rank-one-boundary}.
	Write $P=e_1e_1^T$, $T=vv^T$, and let $\mathcal E_c$ be pinching
	in an orthonormal eigenbasis of $R_c$.
	The proof of Theorem~\ref{thm:transport-classification} shows that
	the pinched limiting pair is positive definite and satisfies
	$$
	D_H(\mathcal E_c(e_1e_1^T),\mathcal E_c(vv^T))=L_c(t).
	$$
	Apply the assumed inequality with $\mathcal E_c$ to
	$(A_\varepsilon,B_{\varepsilon,d})$.  Its pinched pair converges to
	the positive definite pair $(\mathcal E_c(P),\mathcal E_c(T))$,
	whereas its unpinched divergence converges to $L_d(t)$.
	Letting $\varepsilon\downarrow0$ gives
	$$
	L_c(t)\le CL_d(t).
	$$
	Now divide by $t^2$ and use Lemma~\ref{lem:boundary-asymptotic} to obtain
	$q_H(c)\le Cq_H(d)$.  Taking the supremum in $c$ and the infimum in
	$d$ yields $b_H\le Ca_H$.  Because $H\not\equiv0$, we have $b_H>0$.
	This proves both optimality and the impossibility of a finite constant
	when $a_H=0$.
	
	The lower bound also applies to (ii), since pinching is completely
	positive and trace preserving.  For (iii), set
	$U=\operatorname{diag}(1,-1)$ and use
	$\mathcal E(X)=(X+UXU^T)/2$.  Taking
	$(A_2,B_2)=(UA_1U^T,UB_1U^T)$ and $\lambda=1/2$ gives (i), by
	orthogonal invariance.  Finally, the embedding
	$$
	A\longmapsto wA\oplus\frac{1-w}{m-2}I_{m-2},\qquad 0<w<1,
	$$
	multiplies every divergence by $w$, respects convex combinations,
	and intertwines pinching with pinching on the first block.
	The factor $w$ cancels, proving the claims in every fixed size
	$m>2$ and on its trace-one slice.
\end{proof}

Consequently, for $a_H>0$ and $0<\theta\le1/2$, the three optimal
constants are related by
\begin{equation}\label{eq:three-sharp-constants}
	K_{\rm triangle}^{1/\theta}
	=C_{\rm data\,processing}=C_{\rm joint\,convexity}
	=\frac{b_H}{a_H}.
\end{equation}
Each is therefore equal to one precisely for a positive quadratic
kernel $H(x)=\gamma(x-1)^2$.

\section{Alternative-mean trace divergences}
\label{sec:alternative}

\subsection{Scalar representation and comparison}
We recall the scalar representation, comparison bounds, and local
coefficient from \cite[Proposition~2.2 and Theorems~2.3, 2.4,
and~3.1]{VSO}.
Let $f$ satisfy the standing assumptions from the introduction
and write $s=f'(1)\in(0,1)$. Set
\begin{equation}\label{eq:G}
	G_f(x)=(1-s)+sx^2-f(x)^2,
	\qquad \gamma_f=s(1-s)-f''(1).
\end{equation}
Analyticity and concavity of $f$ give
\begin{equation}\label{eq:G-jets}
	G_f(1)=G_f'(1)=0,\qquad G_f''(1)=2\gamma_f,
	\qquad \gamma_f\ge s(1-s)>0.
\end{equation}
Consequently, for Hermitian $E$ near zero,
\begin{equation}\label{eq:matrix-taylor}
	G_f(I_m+E)=\gamma_f E^2+O(\|E\|_{\op}^3).
\end{equation}
This follows from scalar Taylor expansion on the eigenvalues of $E$.

With this notation, the trace representation and comparison bounds
take the following form.

\begin{proposition}\label{prop:comparison}
	For $A,B\in\Pm$ and $R$ as in \eqref{eq:R-C},
	\begin{equation}\label{eq:traceG}
		\altPhi_f(A,B)=\Tr\bigl(AG_f(R)\bigr).
	\end{equation}
	With $a_f=s(1-s)$ and $b_f=1-s+s^2$, one has
	\begin{equation}\label{eq:scalar-bounds}
		a_f(x-1)^2\le G_f(x)\le b_f(x-1)^2,
		\qquad x>0,
	\end{equation}
	and consequently
	\begin{equation}\label{eq:bw-bounds}
		a_f\BW(A,B)^2
		\le\altPhi_f(A,B)
		\le b_f\BW(A,B)^2.
	\end{equation}
	For each fixed $f$, the optimal lower and upper comparison constants
	are, respectively, the infimum and supremum over $x>0$ of
	$G_f(x)/(x-1)^2$, where the quotient is extended continuously
	at $x=1$ by the value $\gamma_f$.
	The constants $a_f,b_f$ are sharp uniformly over the representatives
	with fixed derivative $s$ \cite{VSO}, but need not be optimal for an individual
	representative.
\end{proposition}

Let $f_1,\ldots,f_N$ satisfy the standing assumptions, with $N\ge1$,
and let $\mathbf c=(c_1,\ldots,c_N)$ with $c_j>0$.
Recall the notation
\begin{equation}\label{eq:Psi-Q}
	\Psi_{\mathbf c}(A,B)
	=\sum_{j=1}^N c_j\altPhi_{f_j}(A,B),\qquad
	Q(x)=\sum_{j=1}^N c_j f_j(x)^2.
\end{equation}
It is convenient to write
$$
W=\sum_jc_j,\qquad S=\sum_jc_js_j,\qquad
H(x)=W-S+Sx^2-Q(x),\qquad
\gamma=\sum_jc_j\gamma_{f_j}>0,
$$
where $s_j=f_j'(1)$. Proposition~\ref{prop:comparison} gives
\begin{equation}\label{eq:mixture-identities}
	\Psi_{\mathbf c}(A,B)=\Tr(AH(R)),\qquad
	H(1)=H'(1)=0,\qquad H''(1)=2\gamma.
\end{equation}
Moreover, if $a_*=\sum_jc_ja_{f_j}>0$ and
$b_*=\sum_jc_jb_{f_j}$, then
\begin{equation}\label{eq:mixture-bounds}
	a_*\BW(A,B)^2\le\Psi_{\mathbf c}(A,B)\le b_*\BW(A,B)^2.
\end{equation}

\subsection{Metricity, data processing, and boundary extension}
\label{sec:data-processing}

The exact Bures-Wasserstein reduction is algebraic and holds
in every matrix size, including the scalar case.

\begin{proposition}\label{prop:quadratic}
	The following conditions are equivalent for the combination in
	\eqref{eq:Psi-Q}:
	\begin{enumerate}
		\item $Q(x)=\alpha+\beta x+\kappa x^2$ for all $x>0$.
		\item For some constant $\gamma$, $\Psi_{\mathbf c}=\gamma\BW^2$ on $\Pm$ for every $m\ge1$.
		\item For some fixed $m\ge1$ and some constant $\gamma$,
		$\Psi_{\mathbf c}(I_m,x^2I_m)=\gamma\BW(I_m,x^2I_m)^2$ for every $x>0$.
	\end{enumerate}
	When these hold,
	\begin{equation}\label{eq:quadratic-constant}
		\gamma=\frac{\beta}{2}=\sum_{j=1}^Nc_j\gamma_{f_j}
		\ge\sum_{j=1}^Nc_js_j(1-s_j)>0,\qquad s_j=f_j'(1).
	\end{equation}
\end{proposition}
\begin{proof}
	Under (i), $H(x)=W-S+Sx^2-Q(x)$ is quadratic. Since
	$H(1)=H'(1)=0$ and $H''(1)=2\gamma$, we have
	$H(x)=\gamma(x-1)^2$. Comparing the coefficients of $x$ gives
	$\beta=2\gamma$. The trace identity~\eqref{eq:mixture-identities}
	and~\eqref{eq:BW} now give (ii) in every matrix size, and
	\eqref{eq:G-jets} gives the bound in~\eqref{eq:quadratic-constant}.
	Clearly (ii) implies (iii). Under (iii), the scalar trace identity gives
	$H(x)=\gamma(x-1)^2$, whence
	$$
	Q(x)=W-S+Sx^2-\gamma(x-1)^2.
	$$
	This proves (i), with $\beta=2\gamma$.
\end{proof}

\begin{corollary}[Classification of alternative-mean divergences]
	\label{cor:metric-classification}
	Let $f_1,\ldots,f_N$ be nontrivial normalized operator-monotone
	representatives and let $c_j>0$. Use the notation
	in~\eqref{eq:Psi-Q}-\eqref{eq:mixture-identities}, and fix $m\ge2$.
	Let $\mathcal E$ be diagonal pinching on real symmetric
	$2\times2$ matrices. The following are equivalent:
	\begin{enumerate}
		\item $\Psi_{\mathbf c}^{1/2}$ is a metric on $\Pm$;
		\item $\Psi_{\mathbf c}^{\theta}$ satisfies the triangle
		inequality on $\Dreal^\circ$ for some $\theta>0$;
		\item $\Psi_{\mathbf c}$ admits a jointly continuous extension
		from faithful real qubit pairs to $\Dreal\times\Dreal$;
		\item $\Psi_{\mathbf c}(\mathcal E(A),\mathcal E(B))
		\le\Psi_{\mathbf c}(A,B)$ for all $A,B\in\Dreal^\circ$;
		\item $\Psi_{\mathbf c}$ satisfies data processing under every
		positive trace-preserving map in all finite sizes whenever the
		inputs and outputs are positive definite;
		\item $\Psi_{\mathbf c}$ is jointly convex on
		$\Dreal^\circ\times\Dreal^\circ$;
		\item $Q$ is a polynomial of degree at most two;
		\item $\Psi_{\mathbf c}=\gamma\BW^2$ in every matrix size, where
		$\gamma=\sum_jc_j\gamma_{f_j}>0$.
	\end{enumerate}
	For a prescribed $\theta>0$, either the triangle inequality
	or metricity of $\Psi_{\mathbf c}^{\theta}$ on $\Pm$ or $\Dm$
	holds exactly when (vii) holds and $0<\theta\le1/2$.
	The same assertions hold on real symmetric cones.
	In these cases the continuous extension is jointly convex on
	all positive semidefinite pairs and satisfies data processing
	under every positive trace-preserving map. If $Q$ is not
	quadratic, (iv) has a strict violation on faithful real qubit states.
\end{corollary}

\begin{proof}
	By~\eqref{eq:mixture-identities},
	$\Psi_{\mathbf c}=D_H$ for
	$H=\sum_jc_jG_{f_j}=W-S+Sx^2-Q$. The scalar bounds
	in~\eqref{eq:scalar-bounds} show that $H$ is continuous,
	nonnegative, nonzero, and vanishes at $1$.
	Theorem~\ref{thm:transport-classification} therefore gives
	the stated metric, extension, pinching, and convexity
	equivalences. Proposition~\ref{prop:quadratic} identifies
	the quadratic condition with (vii) and fixes the constant
	in (viii). The remaining assertions follow from that theorem
	and Lemma~\ref{lem:BW-convexity-contraction}.
\end{proof}

For the combined kernel $H=\sum_jc_jG_{f_j}$, the optimal
constants in Theorems~\ref{thm:relaxed-triangle}
and~\ref{thm:optimal-data-convexity} are determined by the
infimum and supremum of $H(x)/(x-1)^2$.
The bounds in~\eqref{eq:mixture-bounds} give
$C_{\rm data\,processing}=C_{\rm joint\,convexity}\le b_*/a_*$.
For $0<\theta\le1/2$, they also give
$K_{\rm triangle}\le(b_*/a_*)^\theta$. 
These bounds need not be optimal: the exact constants use
the combined kernel rather than the individual comparison bounds.

When $A>0$ and $B\succeq0$, the formula for $R$ in
\eqref{eq:R-C} is jointly continuous at $(A,B)$. Each $f_j$
is positive and increasing, hence has a finite limit at zero.
The trace formula therefore extends continuously to such pairs.
If $B>0$, the transpose identity \eqref{eq:transpose} gives
the same conclusion. Thus joint continuity can fail only at
pairs for which both matrices are singular.

For the weighted spectral family $f(x)=x^s$, $0<s<1$, the
corresponding kernel is $G_s(x)=1-s+sx^2-x^{2s}$.
Vuong, Shudo, and Osaka~\cite[Corollary~2.5]{VSO} obtained the
sharp comparison constants
$$
a_{G_s}=\min\{s,1-s\},\qquad b_{G_s}=\max\{s,1-s\}.
$$
The monotonicity of the comparison quotient follows from Taylor's
formula with integral remainder, which gives, for $x>0$, 
$$\frac{G_s(x)}{(x-1)^2}=s-2s(2s-1)\int_0^1(1-r)[1+r(x-1)]^{2s-2}\,dr,$$
with the continuous value at $x=1$. Since $2s-2<0$, the integral is strictly decreasing in
$x$. Thus the quotient decreases for $s<1/2$, increases for $s>1/2$, and equals $1/2$ when
$s=1/2$. Its endpoint limits are $1-s$ at zero and $s$ at infinity.
Proposition~\ref{prop:sharp-comparison} and
Theorems~\ref{thm:relaxed-triangle}-\ref{thm:optimal-data-convexity} therefore give, for
every $m\geq2$,
$$\begin{gathered}C_{\rm data\ processing}=C_{\rm joint\ convexity}=\frac{\max\{s,1-s\}}{\min\{s,1-s\}},\\
	K_{\rm triangle}=\left(\frac{\max\{s,1-s\}}{\min\{s,1-s\}}\right)^{\!\theta},\quad 0<\theta\leq\tfrac12.\end{gathered}$$
These constants are already optimal on faithful real qubit states. In particular, all are one exactly at $s=1/2$.

On faithful trace-one states $A,B$, this divergence satisfies
$\altPhi_f(A,B)=1-F_s^{\rm spec}(A,B)$, where $F_s^{\rm spec}$
is the weighted spectral fidelity introduced by Le, Vu, Ho, and
Dinh~\cite{LVHD}, who also studied its behavior under quantum channels.
By Corollary~\ref{cor:metric-classification}, $F_s^{\rm spec}$ admits
a jointly continuous extension to all pairs of real qubit states
if and only if $s=1/2$.

To examine the boundary values, consider the rank-one projections
$$
P=\begin{pmatrix}1&0\\0&0\end{pmatrix},
\qquad
Q=\frac{1}{25}\begin{pmatrix}9&12\\12&16\end{pmatrix}.
$$
On the range of $P$, the compressions of $P$ and $Q$ are the scalars
$1$ and $p=\Tr(PQ)=9/25$. For this scalar pair the transport is
$\sqrt p$, so the trace formula gives $p^s$.

For $0<\varepsilon<1$, set
$$
P_\varepsilon=(1-\varepsilon)P+\varepsilon I_2/2,\qquad
Q_\varepsilon=(1-\varepsilon)Q+\varepsilon I_2/2.
$$
For positive definite $2\times2$ matrices $A,B$, the square-root
formula gives
$$
A^{-1}\sharp B
=\frac{B+\sqrt{\det A\det B}\,A^{-1}}
{\sqrt{\Tr(AB)+2\sqrt{\det A\det B}}}.
$$
Since $\det P_\varepsilon=\det Q_\varepsilon$, we obtain
$$
P_\varepsilon^{-1}\sharp Q_\varepsilon
\longrightarrow
R=\frac{1}{15}\begin{pmatrix}9&12\\12&41\end{pmatrix}.
$$
The eigenvalues of $R$ are $3$ and $1/3$, with spectral weights
$1/10$ and $9/10$ relative to $e_1$, respectively. Thus
$$
\lim_{\varepsilon\downarrow0}
F_s^{\rm spec}(P_\varepsilon,Q_\varepsilon)
=\frac{1}{10}3^{2s}+\frac{9}{10}3^{-2s}.
$$
At $s=1/4$, comparison with the value $p^s$ obtained on the range
of $P$ gives
$$
\lim_{\varepsilon\downarrow0}
F_{1/4}^{\rm spec}(P_\varepsilon,Q_\varepsilon)
=\frac{2\sqrt{3}}{5}
\ne \sqrt{\frac{3}{5}}
=(\Tr(PQ))^{1/4}.
$$

\subsection{The single-representative class}

For a single representative, the classification takes the following form.
\begin{corollary}\label{cor:single-function-classification}
	Let $m\ge2$ and $\theta>0$. The function $\altPhi_f^\theta$ is a metric
	on $\Pm$, or equivalently on $\Dm$, if and only if $0<\theta\le1/2$ and
	\begin{equation}\label{eq:uv}
		f(x)=f_{u,v}(x):=\sqrt{((1-u)+ux)((1-v)+vx)},\qquad u,v\in[0,1],
	\end{equation}
	where $(u,v)\ne(0,0),(1,1)$. In this case
	\begin{equation}\label{eq:single-bw}
		\altPhi_f(A,B)=\frac{u+v-2uv}{2}\BW(A,B)^2.
	\end{equation}
\end{corollary}
\begin{proof}
	The parametrization \eqref{eq:uv} of the representatives with
	quadratic square and the identity \eqref{eq:single-bw} are
	established in \cite[Theorem~4.1 and Corollary~4.2]{VSO}.
	The metric classification follows from
	Corollary~\ref{cor:metric-classification}.
\end{proof}

\subsection{Quadratic combinations and minimal representations}
\label{sec:quadratic}

The dual representative is $f^\perp(x)=x/f(x)$. Like the transpose, it is
positive, normalized, and operator monotone
\cite[proof of Theorem~2.3]{VSO}. The two operations need not coincide.

The following pair is both a transpose pair and a dual pair. Each square
is nonquadratic, but their sum is quadratic.
\begin{example}\label{ex:unweighted-pair}
	For $0<t<1$ define
	$$
	h_t(x)=\frac12\sqrt{t^2(x-1)^2+4x},\qquad
	f_\pm(x)=h_t(x)\pm\frac t2(x-1).
	$$
 Put $u=(1+\sqrt{1-t^2})/2$ and $v=(1-\sqrt{1-t^2})/2$. Then
	$$
	h_t(x)=\sqrt{((1-u)+ux)((1-v)+vx)},
	$$
	so $h_t$ is operator monotone. The function $f_+$ is operator monotone because it is
	$h_t(x)+(t/2)x-t/2$, and it is positive since the square root defining $2h_t$ is strictly
	larger than $t|x-1|$. Direct calculation gives
	$$
	f_-(x)=xf_+(x^{-1})=\frac{x}{f_+(x)}.
	$$
	Thus $f_-$ is both the transpose and the dual of $f_+$, and is also positive normalized operator monotone. Their derivatives are $f_\pm'(1)=(1\pm t)/2$. Their squares satisfy
	$$
	f_+(x)^2+f_-(x)^2=t^2+(2-2t^2)x+t^2x^2.
	$$
	Therefore
	$$
	\altPhi_{f_+}(A,B)+\altPhi_{f_-}(A,B)
	=(1-t^2)\BW(A,B)^2.
	$$
	Neither individual square is quadratic. Otherwise, the square root of $t^2(x-1)^2+4x$ would be rational on an interval. Squaring would give
	a rational identity, which is impossible: a rational square has zeros and
	poles of even order, whereas this quadratic has two simple roots, since its
	discriminant is $16(1-t^2)>0$. By
	Corollary~\ref{cor:metric-classification}, neither summand has a metric power
	on a full cone or trace-one slice of matrix size at least two, but their sum
	has every metric power $0<\theta\le1/2$.
	
	The normalized square root of the sum need not itself be an operator-monotone representative. In fact, let
	$$
	g_t(x)=\sqrt{\tfrac12(f_+(x)^2+f_-(x)^2)},\qquad
	p_t(x)=g_t(x)^2=\frac{t^2}{2}+(1-t^2)x+\frac{t^2}{2}x^2 .
	$$
	Differentiation gives
	$$
	g_t''(x)=\frac{2p_t(x)p_t''(x)-p_t'(x)^2}{4p_t(x)^{3/2}}
	=\frac{2t^2-1}{4p_t(x)^{3/2}}.
	$$
	For $1/\sqrt2<t<1$, this is strictly positive. Thus $g_t$ is not concave and cannot be
	operator monotone. The normalized polynomial $Q/W$ may therefore lie outside the
	single-representative quadratic-square class, even though the combined divergence is a
	positive multiple of squared Bures-Wasserstein distance.
	
\end{example}

The preceding pair supplies the two-representative construction
in the following classification.

\begin{theorem}[Attainable quadratic combinations]
	\label{thm:attainable-quadratics}
	Let $Q(x)=\alpha+\beta x+\kappa x^2$ have real coefficients.
	The following conditions are equivalent:
	\begin{enumerate}
		\item $Q=\sum_{j=1}^N c_jf_j^2$ for some $N\ge1$, positive
		weights $c_j$, and nontrivial normalized positive operator-monotone
		functions $f_j$.
		\item Such a representation exists with $N\le2$.
		\item $\alpha\ge0$, $\beta>0$, and $\kappa\ge0$.
	\end{enumerate}
	If these conditions hold, the least possible number of representatives is
	\begin{equation}\label{eq:minimum-representatives}
		N_{\min}(Q)=
		\begin{cases}
			1,&\beta^2\ge4\alpha\kappa,\\
			2,&\beta^2<4\alpha\kappa.
		\end{cases}
	\end{equation}
	Every such representation satisfies
	$\Psi_{\mathbf c}=(\beta/2)\BW^2$.
\end{theorem}

\begin{proof}
	Suppose (i) holds. Since $Q(x)>0$ for $x>0$, its constant and
	quadratic coefficients satisfy $\alpha\ge0$ and $\kappa\ge0$.
	Proposition~\ref{prop:quadratic} gives
	$\beta/2=\sum_jc_j\gamma_{f_j}>0$, proving (iii).
	
	Assume (iii), and write $W=Q(1)>0$ and
	$\Delta=\beta^2-4\alpha\kappa$.
	If $\Delta\ge0$, set
	$$
	u=\frac{\beta+2\kappa+\sqrt\Delta}{2W},\qquad
	v=\frac{\beta+2\kappa-\sqrt\Delta}{2W}.
	$$
	The inequalities $0\le\sqrt\Delta\le\beta$ imply
	$u,v\in[0,1]$, and direct multiplication gives
	$$
	\frac{Q(x)}W=((1-u)+ux)((1-v)+vx).
	$$
	Thus $f(x)=\sqrt{Q(x)/W}$ is a normalized positive
	operator-monotone function by~\eqref{eq:uv}.
	It is nontrivial because $\beta>0$, so $Q=Wf^2$.
	
	If $\Delta<0$, then $\alpha,\kappa>0$. Put
	$$
	r=\sqrt{\frac\kappa\alpha},\qquad
	t^2=\frac{2\sqrt{\alpha\kappa}}
	{\beta+2\sqrt{\alpha\kappa}}\in(0,1).
	$$
	Let $f_\pm$ be the functions in Example~\ref{ex:unweighted-pair}
	with this parameter $t$, and define
	$$
	g_\pm(x)=\frac{f_\pm(rx)}{f_\pm(r)},\qquad
	c_\pm=\frac\alpha{t^2}f_\pm(r)^2.
	$$
	Positive dilation and normalization preserve operator monotonicity
	and nontriviality. Consequently, $g_\pm$ are admissible
	representatives and $c_\pm>0$. The identity in that example yields
	\begin{align*}
		c_+g_+(x)^2+c_-g_-(x)^2
		&=\frac\alpha{t^2}
		\bigl(f_+(rx)^2+f_-(rx)^2\bigr)\\
		&=\alpha+\frac{2\alpha(1-t^2)r}{t^2}x+\alpha r^2x^2\\
		&=\alpha+\beta x+\kappa x^2.
	\end{align*}
	This proves (ii), and (ii) plainly implies (i).
	
	Finally, if $Q=cf^2$ with $f(1)=1$, then $c=W$ and
	$f=\sqrt{Q/W}$. Direct differentiation gives
	$$
	f''(x)=\frac{4\alpha\kappa-\beta^2}
	{4\sqrt W\,Q(x)^{3/2}}.
	$$
	Concavity of $f$ therefore requires $\Delta\ge0$.
	Together with the constructions above, this proves
	\eqref{eq:minimum-representatives}. The divergence identity follows
	from Proposition~\ref{prop:quadratic}.
\end{proof}

Theorem~\ref{thm:attainable-quadratics} preserves the complete
polynomial $Q$: every finite positive combination with quadratic
$Q$ can be replaced by one with at most two representatives.
Preserving only its associated divergence requires just one
representative, since every positive multiple of $\BW^2$ is
obtained by scaling the divergence of $f(x)=\sqrt x$.

A weighted dual pair gives a second explicit cancellation.
\begin{example}\label{ex:weighted-dual}
	Fix $a>0$ and write $h=\sqrt{1+a}$, $t=\sqrt a$. Set
	$$
	f_-(x)=\frac{\sqrt{x+a}-t}{h-t},\qquad
	f_+(x)=\frac{\sqrt{x+a}+t}{h+t},\qquad c_\pm=(h\pm t)^2.
	$$
	Both functions are positive normalized operator-monotone functions:
	$x\mapsto\sqrt{x+a}$ is operator monotone, and subtracting or adding a
	constant preserves order. Their derivatives are
	$s_-=(h+t)/(2h)$ and $s_+=(h-t)/(2h)$, both in $(0,1)$.
	Moreover, $f_-f_+=x$ because $h^2-t^2=1$, so this is a dual pair.
	Neither $f_-^2$ nor $f_+^2$ is a polynomial: expanding either square leaves a nonzero multiple of $\sqrt{x+a}$, which cannot agree with a polynomial on $(0,\infty)$.
	Nevertheless,
	$$
	c_-f_-(x)^2+c_+f_+(x)^2
	=(\sqrt{x+a}-t)^2+(\sqrt{x+a}+t)^2=2x+4a.
	$$
	Proposition~\ref{prop:quadratic} therefore gives
	\begin{equation}\label{eq:weighted-dual}
		c_-\altPhi_{f_-}(A,B)+c_+\altPhi_{f_+}(A,B)=\BW(A,B)^2.
	\end{equation}
	The unequal weights are essential for this particular cancellation when $a>0$: the coefficient
	of $\sqrt{x+a}$ vanishes exactly when the two weights divided by $(h-t)^2$ and $(h+t)^2$,
	respectively, agree.
	
\end{example}

More generally, \eqref{eq:transpose} and
Proposition~\ref{prop:quadratic} give
\begin{align*}
	\altPhi_f(A,B)+\altPhi_f(B,A)&=\frac\beta2\BW(A,B)^2
	&&\text{if }f(x)^2+x^2f(x^{-1})^2=\alpha+\beta x+\kappa x^2,\\
	\altPhi_f(A,B)+\altPhi_{f^\perp}(A,B)&=\frac\beta2\BW(A,B)^2
	&&\text{if }f(x)^2+x^2/f(x)^2=\alpha+\beta x+\kappa x^2.
\end{align*}
Each displayed quadratic condition is also necessary for the corresponding
exact identity. It is not automatic. For $f(x)=(1+x)/2$, the transpose is
$f$ and $f^\perp(x)=2x/(1+x)$. The transpose sum is quadratic, whereas the
dual sum has a nonremovable pole at $x=-1$ and is not polynomial.
For $f(x)=\sqrt x$, both partners equal $f$ and the sum of their squares is
$2x$.

\subsection{Metric power pullbacks}

An exact reduction to $\BW^2$ also yields metric power pullbacks.
For real positive definite matrices and $p\ne0$,
the normalized pullback $2\BW(A^p,B^p)/|p|$ is Minh's
$\alpha$-Procrustes distance with $\alpha=p/2$ \cite{Minh}.
\begin{corollary}\label{cor:BW-pullbacks}
	Suppose $\Psi_{\mathbf c}=\gamma\BW^2$ as in
	Proposition~\ref{prop:quadratic}. For every $m\ge1$, $0<\theta\le1/2$,
	and real $p\ne0$,
	$$
	\Psi_{\mathbf c}(A^p,B^p)^\theta
	=\gamma^\theta\BW(A^p,B^p)^{2\theta}
	$$
	is a metric on $\Pm$. The case $p=1$ gives the direct powers.
	In particular,
	$$
	\altPhi_{(1-s)+sx}=s(1-s)\BW^2,\qquad
	\altPhi_{\sqrt x}=\tfrac12\BW^2.
	$$
\end{corollary}
\begin{proof}
	Since $\BW$ is a metric, so is $\BW^{2\theta}$ for $0<\theta\le1/2$
	in every matrix size. If $d$ is a metric on $\Pm$, then
	$\widetilde d(A,B)=d(A^p,B^p)$ is also a metric.
	Indeed, nonnegativity, symmetry, and the triangle inequality
	follow directly from those of $d$, while
	$\widetilde d(A,B)=0$ implies $A^p=B^p$ and hence $A=B$.  Expanding the two squared
	representatives gives the last identities.
\end{proof}

\section{Local and commutative geometry}
\label{sec:local-commutative}

\subsection{Symmetry}

We first characterize symmetry on the full cone. For the general kernel $H$ of Section~\ref{sec:metric-powers}, the reverse transport is $R^{-1}$, and hence
$$
D_H(B,A)=\Tr\bigl(AR^2H(R^{-1})\bigr).
$$
It follows that symmetry of $D_H$ on any fixed full cone $\Pm$ is equivalent to
$H(x)=x^2H(x^{-1})$ for all $x>0$: sufficiency follows by functional calculus, and necessity
by taking $A=I_m$, $B=x^2I_m$.

\begin{proposition}\label{prop:symmetry}
	For any fixed $m\ge1$, $\altPhi_f$ is symmetric on $\Pm$ if and only if
	\begin{equation}\label{eq:symmetry}
		f(x)^2-x^2f(x^{-1})^2=(1-2s)(1-x^2)\quad(x>0).
	\end{equation}
	If $\widetilde f(x)=xf(x^{-1})$ is the transpose representative, then
	\begin{equation}\label{eq:transpose}
		\altPhi_f(B,A)=\altPhi_{\widetilde f}(A,B).
	\end{equation}
\end{proposition}
\begin{proof}
	Since $B=RAR$, the reverse transport is $R^{-1}$. Cyclicity gives
	$$
	\Tr\bigl(Bf(R^{-1})^2\bigr)=\Tr\bigl(AR^2f(R^{-1})^2\bigr).
	$$
	Subtracting the divergences therefore gives the trace against $A$ of
	$(1-2s)(I-R^2)-f(R)^2+R^2f(R^{-1})^2$.
	Condition \eqref{eq:symmetry} proves sufficiency by functional calculus.
	Conversely, set $A=I_m$ and $B=x^2I_m$. The resulting scalar equation is
	\eqref{eq:symmetry}. Finally, $\widetilde f'(1)=1-s$, and the same trace
	calculation proves \eqref{eq:transpose}.
\end{proof}

\subsection{The local metric and asymmetry}

We recall the diagonal Hessian formula from
\cite[Theorem~3.1]{VSO} and record the corresponding local expansion
with a remainder uniform on compact sets.

\begin{lemma}\label{lem:local}
	Let $\mathcal K\subset\Pm$ be compact and let
	$\mathcal B\subset\Hm$ be bounded. For $X\in\mathcal K$ and
	$Y\in\mathcal B$, let $K_{X,Y}$ be the unique Hermitian solution of
	$$
	XK_{X,Y}+K_{X,Y}X=Y.
	$$
	Then, as $t\to0$ through real values,
	\begin{equation}\label{eq:uniform-local}
		\altPhi_f(X,X+tY)
		=\gamma_f t^2\Tr(XK_{X,Y}^2)+O(|t|^3),
	\end{equation}
	uniformly for $X\in\mathcal K$ and $Y\in\mathcal B$.
	In particular, for all $A\in\Pm$ and $Y\in\Hm$,
	\begin{equation}\label{eq:hessian}
		\frac12D_2^2\altPhi_f(A,A)[Y,Y]
		=\gamma_f\Tr(AK_{A,Y}^2).
	\end{equation}
\end{lemma}

\begin{proof}
	Let $R(t)=X^{-1}\sharp(X+tY)$. Differentiating $R(t)XR(t)=X+tY$
	at $t=0$, where $R(0)=I_m$, gives $R'(0)=K_{X,Y}$. The transport
	map is analytic and its first two derivatives are bounded on a compact
	neighborhood of $\{(X,X):X\in\mathcal K\}$ in $\Pm\times\Pm$.
	Since $\mathcal B$ is bounded, $K_{X,Y}$ is uniformly bounded and
	$$
	R(t)=I_m+tK_{X,Y}+O(t^2)
	$$
	uniformly for $X\in\mathcal K$ and $Y\in\mathcal B$. Substitution
	in~\eqref{eq:matrix-taylor} and the identity
	$\altPhi_f(X,X+tY)=\Tr(XG_f(R(t)))$ give~\eqref{eq:uniform-local}.
	Its quadratic coefficient gives~\eqref{eq:hessian}.
\end{proof}

The quadratic form
$$
g_A^{\rm BW}(Y,Y)=\Tr(AK_{A,Y}^2),
\qquad AK_{A,Y}+K_{A,Y}A=Y,
$$
is the Bures-Wasserstein Riemannian metric, whose induced length
distance on $\Pm$ is $\BW$ \cite[Theorem~5]{BJL}.
Consequently, the Riemannian metric
$g^{(f)}=\gamma_f g^{\rm BW}$ defined by the diagonal half-Hessian
has length distance
\begin{equation}\label{eq:hessian-distance}
	d_f^{\rm Hess}=\sqrt{\gamma_f}\,\BW.
\end{equation}

In an orthonormal eigenbasis of $A$, write
$A=\operatorname{diag}(\lambda_1,\ldots,\lambda_m)$ and
$Y=(y_{ij})$. The Sylvester equation gives
$(K_{A,Y})_{ij}=y_{ij}/(\lambda_i+\lambda_j)$, and hence
\begin{equation}\label{eq:local-metric-eigenbasis}
	g_A^{(f)}(Y,Y)
	=\gamma_f\sum_{i,j=1}^m
	\frac{\lambda_i|y_{ij}|^2}{(\lambda_i+\lambda_j)^2}
	=\frac{\gamma_f}{2}\sum_{i,j=1}^m
	\frac{|y_{ij}|^2}{\lambda_i+\lambda_j}.
\end{equation}
The last equality follows by interchanging $i$ and $j$ and averaging,
using $|y_{ij}|=|y_{ji}|$. For $\Psi_{\mathbf c}$, the same formula
holds with $\gamma_f$ replaced by $\gamma=\sum_jc_j\gamma_{f_j}$.

By polarization, for Hermitian $Y=(y_{ij})$ and $Z=(z_{ij})$,
$$
g_A^{(f)}(Y,Z)=\frac{\gamma_f}{2}\operatorname{Re}
\sum_{i,j=1}^m\frac{y_{ij}\overline{z_{ij}}}{\lambda_i+\lambda_j}.
$$

The next proposition identifies the cubic term of the difference between the two orientations of the divergence.

\begin{proposition}\label{prop:cubic-asymmetry}
	Let $A\in\Pm$, $Y\in\Hm$, and let $K$ solve $AK+KA=Y$. Then
	\begin{equation}\label{eq:cubic-asymmetry}
		\altPhi_f(A,A+tY)-\altPhi_f(A+tY,A)
		=\frac{G_f'''(1)}{3}\,t^3\Tr(AK^3)+O(t^4).
	\end{equation}
	The remainder is uniform for $A$ in a compact subset of $\Pm$
	and $Y$ in a bounded subset of $\Hm$. For $\Psi_{\mathbf c}$,
	the same formula holds with $G_f$ replaced by $H=\sum_jc_jG_{f_j}$.
\end{proposition}

\begin{proof}
	Put $R_t=A^{-1}\sharp(A+tY)$ and write $J_f(x)=G_f(x)-x^2G_f(x^{-1})$.
	Since the reverse transport is $R_t^{-1}$, the trace calculation in
	Proposition~\ref{prop:symmetry} identifies the left side of
	\eqref{eq:cubic-asymmetry} with $\Tr(AJ_f(R_t))$.
	Write $G_f(1+z)=\gamma_f z^2+h_fz^3+O(z^4)$, where
	$h_f=G_f'''(1)/6$. Substituting $-z/(1+z)$ for $z$ gives
	$$
	(1+z)^2G_f((1+z)^{-1})=\gamma_fz^2-h_fz^3+O(z^4).
	$$
	Hence $J_f(1+z)=2h_fz^3+O(z^4)$. Differentiating
	$R_tAR_t=A+tY$ at $t=0$ yields $R'_0=K$, so
	$R_t-I_m=tK+O(t^2)$. Applying the scalar expansion to $R_t$ by
	functional calculus proves \eqref{eq:cubic-asymmetry}.
	On the indicated sets, $(A,A+tY)$ remains in a compact subset of
	$\Pm\times\Pm$ for sufficiently small $|t|$. The bounded derivatives
	of the analytic transport map there make its expansion uniform, and
	the spectra of $R_t$ stay uniformly close to $1$.
	The formula for $\Psi_{\mathbf c}$ follows by summation.
\end{proof}

Taking $Y=2A$ gives $K=I_m$, so $G_f'''(1)\ne0$ implies asymmetry
even on scalar multiples of $A$. For some representatives the first
nonzero term occurs at order five.
Indeed, $f(x)=2(x+1)/(x+3)=2-4/(x+3)$ is normalized and operator
monotone by order reversal under inversion. For this $f$, $s=1/4$,
and its antisymmetric kernel is
$$
J_f(x)=-\frac{(x-1)^5(x+1)}{2(x+3)^2(3x+1)^2}.
$$
Along $B=x^2A$ the difference of the two divergences is
$J_f(x)\Tr A$. Its zero at $x=1$ has order five, so $G_f'''(1)=0$
and the divergence is asymmetric.

The local expansion also shows that for exponents greater than $1/2$, the triangle inequality fails along every nonzero direction at every positive definite base point.

\begin{proposition}\label{prop:obstruction}
	Let $\theta>1/2$. For every $A\in\Pm$ and $0\ne Y\in\Hm$, all sufficiently
	small $t>0$ satisfy
	$$
	\Psi_{\mathbf c}(A,A+2tY)^\theta>
	\Psi_{\mathbf c}(A,A+tY)^\theta+
	\Psi_{\mathbf c}(A+tY,A+2tY)^\theta.
	$$
	The same conclusion holds within $\Dm$ whenever $m\ge2$, $A\in\Dm$,
	and $Y\ne0$ is traceless. In particular, $\Psi_{\mathbf c}$ itself is not
	a metric on $\Pm$.
\end{proposition}
\begin{proof}
	Put $K=K_{A,Y}$. Since $Y\ne0$, the Sylvester equation
	$AK+KA=Y$ implies $K\ne0$, and hence
	$$
	\tau:=\Tr(AK^2)=\|KA^{1/2}\|_2^2>0.
	$$
	Applying Lemma~\ref{lem:local} at the fixed base point $A$,
	summing with weights $c_j$, and using $K_{A,2Y}=2K_{A,Y}$,
	we obtain
	$$
	\begin{aligned}
		\Psi_{\mathbf c}(A,A+tY)
		&=\gamma\tau t^2+O(t^3),\\
		\Psi_{\mathbf c}(A,A+2tY)
		&=4\gamma\tau t^2+O(t^3).
	\end{aligned}
	$$  For the third increment, put $K_t=K_{A+tY,Y}$.
	The equations
	$$
	(A+tY)K_t+K_t(A+tY)=Y,\qquad AK+KA=Y
	$$
	give
	$$
	(A+tY)(K_t-K)+(K_t-K)(A+tY)=-t(YK+KY).
	$$
	In an eigenbasis of $A+tY$ with eigenvalues
	$\lambda_1,\ldots,\lambda_m$, the preceding Sylvester equation gives
	$(K_t-K)_{ij}=-t(YK+KY)_{ij}/(\lambda_i+\lambda_j)$
	(cf.~\cite[Section~4]{BJL}). Taking the Hilbert-Schmidt norm gives
	$$
	\|K_t-K\|_2
	\le
	\frac{t\|YK+KY\|_2}{2\lambda_{\min}(A+tY)}
	=O(t),
	$$
	since $\lambda_{\min}(A+tY)\to\lambda_{\min}(A)>0$.
	Thus $K_t=K+O(t)$ and
	$$
	\Tr\bigl((A+tY)K_t^2\bigr)
	=\Tr(AK^2)+O(t)
	=\tau+O(t).
	$$
	For small $t$, the base points $A+tY$ remain in a fixed compact
	subset of $\Pm$. Applying Lemma~\ref{lem:local} at these base
	points and summing with weights $c_j$, we obtain
	$$
	\begin{aligned}
		\Psi_{\mathbf c}(A+tY,A+2tY)
		&=\gamma t^2\Tr\bigl((A+tY)K_t^2\bigr)+O(t^3)\\
		&=\gamma\tau t^2+O(t^3).
	\end{aligned}
	$$
	
	For $a>0$, we have
	$(at^2+O(t^3))^\theta
	=a^\theta t^{2\theta}+o(t^{2\theta})$
	as $t\downarrow0$.
	Applying this to the three increments gives
	$$
	\begin{aligned}
		&\Psi_{\mathbf c}(A,A+2tY)^\theta
		-\Psi_{\mathbf c}(A,A+tY)^\theta\\
		&\qquad
		-\Psi_{\mathbf c}(A+tY,A+2tY)^\theta\\
		&\quad
		=(\gamma\tau)^\theta(2^{2\theta}-2)t^{2\theta}
		+o(t^{2\theta}).
	\end{aligned}
	$$
	Since $\gamma\tau>0$ and $\theta>1/2$, the leading coefficient
	is positive. Hence the displayed difference is positive for
	all sufficiently small $t>0$.
	The three matrices are positive definite whenever
	$2t\|Y\|_{\op}<\lambda_{\min}(A)$.
	If $\Tr A=1$ and $\Tr Y=0$, they also have trace one.
\end{proof}

\subsection{Fidelity distances and the trace-one length metric}

On the trace-one slice the same reduction represents three familiar
distances at once. The root fidelity $F$ is used here; the fidelity
convention $F^2$ would change the written formulas.
\begin{corollary}\label{cor:angles}
	Suppose $\Psi_{\mathbf c}=(\beta/2)\BW^2$ with $\beta>0$ and set
	$z=\Psi_{\mathbf c}/\beta$ on $\Dm$. Then $z=1-F$, and
	\begin{align}
		d_{\rm BA}&=\arccos(1-z)=2\arcsin\sqrt{z/2},\label{eq:angle}\\
		d_{\rm ch}&=\sqrt{2z}=\BW|_{\Dm\times\Dm},\label{eq:chord}\\
		d_{\rm sin}&=\sqrt{2z-z^2}=\sqrt{1-F^2}\label{eq:sine}
	\end{align}
	are metrics. Every $d_{\rm BA}^{\alpha}$, $0<\alpha\le1$, is also a metric.
	For every representative $f$ satisfying the standing assumptions, the
	length distance of $g^{(f)}$ restricted to $\Dm$ is
	$\sqrt{\gamma_f}\,d_{\rm BA}$.
\end{corollary}
\begin{proof}
	For $A,B\in\Dm$, \eqref{eq:BW} and the assumed exact reduction
	give
	$$
	z(A,B)=\frac{\Psi_{\mathbf c}(A,B)}{\beta}
	=\frac12\BW(A,B)^2
	=1-F(A,B).
	$$
	Consequently, the distances in
	\eqref{eq:angle}-\eqref{eq:sine} are precisely the angle,
	Bures, and $C$ metrics discussed in \cite[Section~III]{GLN},
	respectively. The fidelity used in that reference is
	$F(A,B)^2$ in our notation. Their metricity therefore follows
	from the cited results.
	
	For $0<\alpha\le1$, the metricity of $d_{\rm BA}^{\alpha}$
	follows from the metric-power property used in the proof of
	Theorem~\ref{thm:transport-classification}.
	
	Finally, \eqref{eq:hessian} gives
	$$
	g^{(f)}=\gamma_f g^{\rm BW}.
	$$
	By \cite[Theorem~6]{Oostrum}, the length distance induced by
	the restriction of $g^{\rm BW}$ to $\Dm$ is $d_{\rm BA}$.
	Multiplying a Riemannian metric by the positive constant
	$\gamma_f$ multiplies all curve lengths, and hence the
	induced length distance, by $\sqrt{\gamma_f}$.
	Thus the length distance of $g^{(f)}$ restricted to $\Dm$ is
	$\sqrt{\gamma_f}\,d_{\rm BA}$ for every representative $f$
	satisfying the standing assumptions.
\end{proof}
Restricting $d_f^{\rm Hess}$ to the slice gives $\sqrt{\gamma_f}\,d_{\rm ch}$,
whereas restricting paths to the slice gives $\sqrt{\gamma_f}\,d_{\rm BA}$. On the full cone $F$ can exceed $1$,
so $\arccos F$ is not a distance formula there.

\subsection{Commutative metricity and matrix failure}
\label{subsec:harmonic}

Symmetry alone does not suffice for square-root metricity, even on the scalar cone.

\begin{example}\label{ex:scalar-failure}
	The normalized operator-monotone function
	$$
	f(x)=\frac{(1+\sqrt{x})^2}{4}=\frac14+\frac12\sqrt x+\frac14x
	$$
	is equal to its transpose and has derivative $1/2$ at one. Direct evaluation gives
	$$
	\altPhi_f(1,16)=\frac{55}{16},\quad
	\altPhi_f(16,81)=\frac{151}{16},\quad
	\altPhi_f(1,81)=25.
	$$
	Since $\sqrt{55}+\sqrt{151}<20$, the square-root triangle inequality fails.
\end{example}

\begin{proposition}\label{prop:harmonic-scalar}
	For $f(x)=2x/(1+x)$, the square root of $\altPhi_f$ is a metric on $(0,\infty)$ and on the positive definite part of any fixed commutative matrix
	algebra containing a positive definite matrix. Hence all powers $\altPhi_f^\theta$, $0<\theta\le1/2$, are metrics on those domains.
\end{proposition}
\begingroup
\setlength{\abovedisplayskip}{5pt plus 2pt minus 2pt}
\setlength{\belowdisplayskip}{5pt plus 2pt minus 2pt}
\setlength{\abovedisplayshortskip}{0pt plus 2pt}
\setlength{\belowdisplayshortskip}{3pt plus 2pt minus 2pt}
\begin{proof}
	Write the scalar inputs as $a^2,b^2$ and put
	$$
	\psi(a)(t)=2a^2\sqrt t\,e^{-at},\qquad t>0.
	$$
	Then $\psi(a)\in L^2(0,\infty)$ and
	$$
	\langle\psi(a),\psi(b)\rangle
	=4a^2b^2\int_0^\infty te^{-(a+b)t}\,dt
	=\frac{4a^2b^2}{(a+b)^2},\qquad \|\psi(a)\|_2^2=a^2.
	$$
	Consequently,
	$$
	\altPhi_f(a^2,b^2)=\frac12(a^2+b^2)-\frac{4a^2b^2}{(a+b)^2}
	=\frac12\|\psi(a)-\psi(b)\|_2^2.
	$$
	The embedding is injective because its norm is $a$. This proves scalar
	metricity. Simultaneous diagonalization identifies the divergence on a
	fixed commutative algebra with the sum of the coordinate divergences, so
	its square root is the corresponding Hilbert product metric. Raising a
	metric to a power in $(0,1]$ proves the last assertion.
\end{proof}

We refer to $\altPhi_f$ with $f(x)=2x/(1+x)$ as the harmonic divergence.
The following rational matrices give a fully explicit failure in matrix size two.

\begin{example}\label{ex:harmonic-matrix}
	Let $\varepsilon=10^{-6}$ and set
	$$
	A=\operatorname{diag}(1,\varepsilon),\qquad
	R_1=\begin{pmatrix}1&1/2\\1/2&1\end{pmatrix},\qquad
	R_2=\begin{pmatrix}1&1/2\\1/2&2\end{pmatrix},\qquad
	B_j=R_jAR_j.
	$$
	All these matrices are positive definite and rational. For $f(x)=2x/(1+x)$,
	$$
	f(R_1)=\frac1{15}\begin{pmatrix}14&4\\4&14\end{pmatrix},\qquad
	f(R_2)=\frac1{23}\begin{pmatrix}22&4\\4&30\end{pmatrix}.
	$$
	Since $R_j=A^{-1}\sharp B_j$, exact trace calculation gives
	$$
	\altPhi_f(A,B_1)=\frac{329(1+\varepsilon)}{1800}>(427/1000)^2,
	\qquad
	\altPhi_f(A,B_2)=\frac{761+3781\varepsilon}{4232}<(425/1000)^2.
	$$
	Furthermore,
	$$
	G_f(x)=(x-1)^2\left(\frac12+\frac{x}{(1+x)^2}\right)
	\le\frac34(x-1)^2.
	$$
	The factor bound therefore yields
	$$
	\sqrt{\altPhi_f(B_2,B_1)}\le\frac{\sqrt3}{2}\BW(B_2,B_1)
	\le\frac{\sqrt3}{2}\|(R_2-R_1)A^{1/2}\|_2
	=\frac{\sqrt3}{2}\sqrt\varepsilon<1/1000.
	$$
	Consequently,
	$$
	\sqrt{\altPhi_f(A,B_2)}+\sqrt{\altPhi_f(B_2,B_1)}
	<\frac{426}{1000}<\frac{427}{1000}
	<\sqrt{\altPhi_f(A,B_1)}.
	$$
	This verifies the triangle violation without numerical approximations.
	Corollary~\ref{cor:metric-classification} further shows that no positive power of the harmonic
	divergence can be a metric on $\Pm$ or $\Dm$ when $m\ge2$.
	
	For this representative, the displayed formula for $G_f$ gives
	$a_{G_f}=1/2$ and $b_{G_f}=3/4$, since $x/(1+x)^2$ has supremum
	$1/4$ and infimum $0$ on $(0,\infty)$. By
	Theorem~\ref{thm:relaxed-triangle}, the optimal triangle constant for
	$\sqrt{\altPhi_f}$ on $\Pm$ and on $\Dm$ is $\sqrt{3/2}$ for every
	$m\ge2$. Theorem~\ref{thm:optimal-data-convexity} also gives
	the optimal data-processing and joint-convexity constants
	$C_{\rm data\,processing}=C_{\rm joint\,convexity}=3/2$
	for the harmonic divergence, already on faithful real qubit states.
	On the positive definite part of any fixed commutative matrix
	algebra containing a positive definite matrix, the optimal triangle
	constant for $\sqrt{\altPhi_f}$ is $1$. Proposition~\ref{prop:harmonic-scalar} gives the upper bound.
	For the lower bound, take a positive definite $P$ in the algebra and
	use the triple $(P,P,2P)$ in \eqref{eq:optimal-triangle}. In particular, on a trace-one
	diagonal slice of size at least two, the constant is also $1$, by choosing two distinct
	faithful diagonal states and repeating the first one in the triangle.
	
\end{example}

\section{Three classical metrics as limits}
\label{sec:classical-limits}

We now recover three classical metrics by normalized limits. These formulas
hold for every representative $f$ considered above, without the quadratic
condition. Recall that $C_{A,B}=A^{-1/2}BA^{-1/2}$ and
$\gamma_f=s(1-s)-f''(1)>0$.

We first isolate the growth estimate used for the Thompson limit.
\begin{lemma}\label{lem:universal-growth}
	For every $n\ge1$ and $T\in\mathbb P_n$, the limit
	\begin{equation}\label{eq:universal-growth}
		\mathcal L_f(T):=\lim_{r\to\infty}\frac1r
		\log\bigl(1+\altPhi_f(I_n,T^r)\bigr)
		=\max\{0,\log\lambda_{\max}(T)\}
	\end{equation}
	exists. In particular, it is independent of $f$.
	
	More precisely, with $h(T)=\max\{0,\log\lambda_{\max}(T)\}$, for every
	$r>0$ one has
	\begin{equation}\label{eq:one-sided-growth}
		\frac{a_f}{1+a_f}\,e^{r h(T)}
		\le 1+\altPhi_f(I_n,T^r)
		\le (1+nb_f)e^{r h(T)} .
	\end{equation}
\end{lemma}
\begin{proof}
	Let $\lambda_1,\ldots,\lambda_n>0$ be the eigenvalues of $T$.
	Since $I_n^{-1}\sharp T^r=T^{r/2}$, \eqref{eq:BW} gives
	$$
	\BW(I_n,T^r)^2
	=\Tr\bigl((T^{r/2}-I_n)^2\bigr)
	=\sum_{i=1}^n(\lambda_i^{r/2}-1)^2.
	$$
	Proposition~\ref{prop:comparison} therefore yields
	\begin{equation}\label{eq:growth-squeeze}
		a_f\sum_{i=1}^n(\lambda_i^{r/2}-1)^2
		\le\altPhi_f(I_n,T^r)
		\le b_f\sum_{i=1}^n(\lambda_i^{r/2}-1)^2.
	\end{equation}

	Put $y=e^{r h(T)/2}\ge1$. Each term
	$(\lambda_i^{r/2}-1)^2$ is at most $\max\{1,\lambda_i^r\}\le y^2$.
	Their sum is at least $(y-1)^2$. For $y>1$ one term attains this value, and for $y=1$ the lower bound is zero.
	It follows from \eqref{eq:growth-squeeze} that
	$$
	1+a_f(y-1)^2\le 1+\altPhi_f(I_n,T^r)
	\le 1+nb_f y^2\le(1+nb_f)y^2.
	$$
	Cauchy-Schwarz gives
	$y^2=(1+(y-1))^2\le(1+a_f^{-1})(1+a_f(y-1)^2)$.
	This proves \eqref{eq:one-sided-growth}. Taking logarithms and dividing
	by $r$ gives \eqref{eq:universal-growth} as $r\to\infty$.
	
\end{proof}
The same argument applies to a wider class of nonnegative functionals.
\begin{remark}\label{rem:universal-scope}
	Suppose that, for each $n\ge1$, $H_n:\mathbb P_n\to[0,\infty)$ satisfies
	$$
	a_n\Tr\bigl((T^{1/2}-I_n)^2\bigr)
	\le H_n(T)\le
	b_n\Tr\bigl((T^{1/2}-I_n)^2\bigr)
	\qquad(T\in\mathbb P_n),
	$$
	where $0<a_n\le b_n<\infty$ are independent of $T$. The proof of
	Lemma~\ref{lem:universal-growth} gives
	$$
	\lim_{r\to\infty}\frac1r\log\bigl(1+H_n(T^r)\bigr)
	=\max\{0,\log\lambda_{\max}(T)\}.
	$$
	Thus the Thompson limit below remains valid when each expression
	$\altPhi_f(I_n,U)$ is replaced by $H_n(U)$. Indeed,
	$\max\{1+u,1+v\}\le1+u+v\le2\max\{1+u,1+v\}$ for $u,v\ge0$.
	Applying the one-sided limit at $T$ and $T^{-1}$ therefore gives
	$\max\{h(T),h(T^{-1})\}=\|\log T\|_{\op}$ for the two-sided limit. The constants may depend on
	$n$, since every limit is taken in a fixed matrix size.
\end{remark}

We now state the three metric limits together.
\begin{proposition}\label{prop:classical-limits}
	For every $m\ge1$ and $A,B\in\Pm$, the affine-invariant Riemannian, log-Euclidean,
	and Thompson distances satisfy
	\begin{align}
		\AI(A,B)
		&=\|\log C_{A,B}\|_2
		=\lim_{p\to0}\frac{2}{\sqrt{\gamma_f}\,|p|}
		\sqrt{\altPhi_f(I_m,C_{A,B}^p)},
		\label{eq:classical-AI}\\
		\LE(A,B)
		&=\|\log B-\log A\|_2
		=\lim_{p\to0}\frac{2}{\sqrt{\gamma_f}\,|p|}
		\sqrt{\altPhi_f(A^p,B^p)},
		\label{eq:classical-LE}\\
		\Th(A,B)
		&=\|\log C_{A,B}\|_{\op}
		\notag\\[-2pt]
		&=\lim_{r\to\infty}\frac1r\log\left(
		1+\altPhi_f(I_m,C_{A,B}^r)
		+\altPhi_f(I_m,C_{A,B}^{-r})\right).
		\label{eq:classical-Th}
	\end{align}
	Both small-power limits hold through positive and negative values of $p$.
	After the displayed normalizations, all three limits are independent of $f$.
	
	Write $T_{f,r}(A,B)$ for the normalized logarithm on the right of
	\eqref{eq:classical-Th}. For every $r>0$,
	\begin{equation}\label{eq:th-uniform}
		-\frac{\log(1+a_f^{-1})}{r}
		\le T_{f,r}(A,B)-\Th(A,B)
		\le \frac{\log(1+2mb_f)}{r}.
	\end{equation}
	Thus the Thompson approximation converges uniformly on $\Pm\times\Pm$
	in each fixed matrix size.
\end{proposition}
\begin{proof}
	We first prove \eqref{eq:classical-LE}.
	Fix $A,B\in\Pm$ and put
	$$
	L=\log A,\qquad M=\log B,\qquad
	R_p=(A^p)^{-1}\sharp B^p.
	$$
	All matrix remainder estimates below are in operator norm.
	The representation
	$$
	R_p
	=e^{-pL/2}
	\left(e^{pL/2}e^{pM}e^{pL/2}\right)^{1/2}
	e^{-pL/2}
	$$
	and analyticity of the principal square-root map show that
	$R_p$ is real analytic near $p=0$.
	Since $R_0=I_m$, we may write
	$$
	R_p=I_m+pH+O(p^2)
	$$
	for some Hermitian matrix $H$.
	The Riccati identity gives
	$$
	R_pe^{pL}R_p=e^{pM}.
	$$
	Expanding its left-hand side, we obtain
	$$
	\begin{aligned}
		R_pe^{pL}R_p
		&=(I_m+pH+O(p^2))(I_m+pL+O(p^2))
		(I_m+pH+O(p^2))\\
		&=I_m+p(2H+L)+O(p^2).
	\end{aligned}
	$$
	Comparing this with
	$e^{pM}=I_m+pM+O(p^2)$ yields $2H+L=M$.
	Thus, with $\Delta=M-L$,
	$$
	E_p:=R_p-I_m=\frac p2\Delta+O(p^2),
	\qquad
	E_p^2=\frac{p^2}{4}\Delta^2+O(|p|^3).
	$$
	
	Applying \eqref{eq:matrix-taylor} to $E_p$ gives
	$$
	\begin{aligned}
		G_f(R_p)
		&=\gamma_fE_p^2+O(\|E_p\|_{\op}^3)\\
		&=\frac{\gamma_fp^2}{4}\Delta^2+O(|p|^3).
	\end{aligned}
	$$
	Moreover, $A^p-I_m=O(|p|)$ and $G_f(R_p)=O(p^2)$, so
	$$
	(A^p-I_m)G_f(R_p)=O(|p|^3).
	$$
	The trace representation in
	Proposition~\ref{prop:comparison} therefore yields
	$$
	\begin{aligned}
		\altPhi_f(A^p,B^p)
		&=\Tr\bigl(A^pG_f(R_p)\bigr)\\
		&=\Tr\bigl(G_f(R_p)\bigr)
		+\Tr\bigl((A^p-I_m)G_f(R_p)\bigr)\\
		&=\frac{\gamma_fp^2}{4}\Tr(\Delta^2)+O(|p|^3).
	\end{aligned}
	$$
	
	Since $\Delta$ is Hermitian, $\Tr(\Delta^2)=\|\Delta\|_2^2$.
	For $p\ne0$, dividing the preceding expansion gives
	$$
	\frac{4}{\gamma_fp^2}\altPhi_f(A^p,B^p)
	=\|M-L\|_2^2+O(|p|).
	$$
	Taking square roots yields
	$$
	\lim_{p\to0}
	\frac{2}{\sqrt{\gamma_f}\,|p|}
	\sqrt{\altPhi_f(A^p,B^p)}
	=\|\log B-\log A\|_2.
	$$
	The estimates hold for both positive and negative $p$.
	This proves \eqref{eq:classical-LE}.
	Applying this formula to the pair $(I_m,C_{A,B})$ and using
	$\log I_m=0$ proves \eqref{eq:classical-AI}.
	If $A=B$, both identities hold with zero on each side.

	For the Thompson estimate, put $C=C_{A,B}$ and $S=C\oplus C^{-1}$.
	Because $\altPhi_f(I_n,U)=\Tr G_f(U^{1/2})$, block functional
	calculus gives
	$$
	1+\altPhi_f(I_{2m},S^r)
	=1+\altPhi_f(I_m,C^r)+\altPhi_f(I_m,C^{-r})
	=e^{rT_{f,r}(A,B)}.
	$$
	The largest eigenvalue of $S$ is
	$\max\{\lambda_{\max}(C),\lambda_{\min}(C)^{-1}\}$, so
	$h(S)=\|\log C\|_{\op}=\Th(A,B)$.
	Apply \eqref{eq:one-sided-growth} to $S$ with $n=2m$ and take logarithms.
	Division by $r$ gives \eqref{eq:th-uniform} and hence
	\eqref{eq:classical-Th}.

	The limiting distances are the standard affine-invariant Riemannian~\cite{Bhatia}, log-Euclidean~\cite{AFPA}, and Thompson~\cite[Section~2, Lemma~2]{Thompson} metrics.
	
\end{proof}

\begin{remark}\label{rem:centered}
	For $p\ne0$, consider the centered approximation
	$$
	E_{f,p}(A,B)=\frac{2}{\gamma_fp^2}
	\bigl[\altPhi_f(A^p,B^p)+\altPhi_f(A^{-p},B^{-p})\bigr].
	$$
	As $p\to0$, the two squared distances admit the approximations
	$$
	\begin{aligned}
		E_{f,p}(A,B)&=\LE(A,B)^2+O(p^2),\\
		E_{f,p}(I_m,C_{A,B})&=\AI(A,B)^2+O(p^2).
	\end{aligned}
	$$
	Both remainders are uniform for $(A,B)$ in compact subsets of
	$\Pm\times\Pm$. Indeed, $F_{A,B}(p)=\altPhi_f(A^p,B^p)$ is real
	analytic in $(A,B,p)$, and the proof of
	Proposition~\ref{prop:classical-limits} gives its expansion through
	order two as $\frac14\gamma_f\LE(A,B)^2p^2+O(|p|^3)$.
	Adding the Taylor expansions through order three at $p$ and $-p$
	cancels the cubic terms. The resulting $O(p^4)$ bound is uniform on
	compact sets because the fourth derivative in $p$ is bounded there for
	$|p|\le1$. This proves the first formula. The second follows by applying
	the first to $(I_m,C_{A,B})$ and using
	$\LE(I_m,C_{A,B})=\|\log C_{A,B}\|_2=\AI(A,B)$.
	The continuity of $(A,B)\mapsto C_{A,B}$ preserves the compact-set
	bound.
\end{remark}

When $A$ and $B$ commute, $\log C_{A,B}=\log B-\log A$, so the two
small-power limits agree. They can differ strictly otherwise. For $t>0$, set
$$
A=\begin{pmatrix}e^t&0\\0&e^{-t}\end{pmatrix},\qquad
B=\begin{pmatrix}\cosh t&\sinh t\\\sinh t&\cosh t\end{pmatrix}
$$
The corresponding distances satisfy
$$
\LE(A,B)=2t,\qquad
\AI(A,B)=\sqrt2\,\arcosh(\cosh^2t)>2t.
$$
Indeed,
$$
\log A=t\begin{pmatrix}1&0\\0&-1\end{pmatrix},
\qquad
\log B=t\begin{pmatrix}0&1\\1&0\end{pmatrix},
$$
which gives $\LE(A,B)=2t$.
Also, $\det C_{A,B}=1$ and $\Tr C_{A,B}=2\cosh^2t$.
Thus the eigenvalues of $C_{A,B}$ are $e^q$ and $e^{-q}$,
where $q=\arcosh(\cosh^2t)$, giving $\AI(A,B)=\sqrt2\,q$.
Finally,
$$
\cosh^2t-\cosh(\sqrt2t)
=\sum_{k=2}^{\infty}
\frac{(2^{2k-1}-2^k)t^{2k}}{(2k)!}>0
\qquad(t>0).
$$
Since $\arcosh$ is strictly increasing, this implies
$\AI(A,B)>2t$.

The normalization for a Bures-Wasserstein power pullback follows from the
same small-power limit. Taking $f(x)=(1+x)/2$, for which
$\altPhi_f=\BW^2/4$ and $\gamma_f=1/4$, in
\eqref{eq:classical-LE} gives
\begin{equation}\label{eq:BW-power-normalization}
	\lim_{p\to0}\frac{2}{|p|}\BW(A^p,B^p)=\LE(A,B).
\end{equation}
For real positive definite matrices, \eqref{eq:BW-power-normalization}
recovers Minh's log-Euclidean limit for the $\alpha$-Procrustes
distance \cite{Minh}.

\section{Further directions}
\label{sec:further}

Theorem~\ref{thm:relaxed-triangle} determines the optimal
relaxed triangle constant for $0<\theta\le1/2$.
Under the same quadratic upper bound, for $\theta>1/2$ and
$a_H>0$, the comparison with $\BW^2$
still gives a finite relaxed triangle constant, but the local and rank-one boundary lower
bounds need not coincide. The exact constant for nonquadratic kernels in this range is not
determined by the present argument.

The harmonic example also suggests a separate scalar
classification problem. Which normalized operator-monotone
representatives $f$ make $\altPhi_f^{1/2}$ a metric on
$(0,\infty)$? Such scalar metricity extends to every fixed
commutative matrix algebra by taking the Euclidean product
of the coordinate distances. The Hilbert-space realization
in Proposition~\ref{prop:harmonic-scalar} is one sufficient
mechanism; a general criterion would clarify how noncommutativity affects metricity on the full matrix cone.

\section*{Declaration of generative AI use}

During the preparation and revision of this manuscript, the authors used ChatGPT (OpenAI) to
assist with mathematical calculations, development of examples, exploration and checking of
proofs, and language editing. The authors reviewed and edited the output and take full
responsibility for the final manuscript.

\end{document}